\documentclass[11pt,letterpaper]{article}

\usepackage[T1]{fontenc}
\usepackage{lmodern}
\usepackage[margin=1in]{geometry}
\usepackage{microtype}
\usepackage{amsmath,amssymb}
\usepackage{graphicx}
\usepackage{wrapfig}
\usepackage{booktabs}
\usepackage{subcaption}
\usepackage{placeins}
\usepackage[numbers,sort&compress]{natbib}
\usepackage[hyphens]{url}
\usepackage[hidelinks]{hyperref}

\graphicspath{{figures/}}

\hypersetup{
  pdftitle={Multiobjective Aerodynamic Design Optimization Across Operating Conditions with Decoupled Evaluations},
  pdfauthor={Peter Bachman and Ashwin Renganathan}
}

\title{Multiobjective Aerodynamic Design Optimization Across Operating Conditions with Decoupled Evaluations}
\author{%
  Peter Bachman\thanks{Graduate Research Assistant, Aerospace Engineering, 556 White Course Dr}
  \quad and \quad
  Ashwin Renganathan\thanks{Assistant Professor, Aerospace Engineering and the Institute of Computational and Data Science (ICDS), 556 White Course Dr. AIAA Associate Fellow}\\[0.5em]
  \small\textit{The Pennsylvania State University, University Park, PA 16802}
}
\date{}

\begin{document}

\maketitle

\begin{abstract}
Principled aerodynamic design optimization of an aircraft must take into account the varying operating conditions that exist across a typical flight envelope, including the constant changes in cruise.
We argue that it is thus preferable to utilize multiobjective optimization that considers each sub-segment simultaneously to produce a set of Pareto optimal solutions.
A major problem with this approach is that evaluating Computational Fluid Dynamics (CFD) for each condition at each iteration is expensive, such that it is desirable to reduce the number of function evaluations.
To overcome this challenge, we propose a multiobjective Bayesian optimization (MOBO) technique with Gaussian process (GP) surrogate models, which is sample efficient in nature and can vastly improve the design process.
The operating conditions are prescribed, and the GP posterior quantifies epistemic uncertainty about the objective and constraint functions.
Existing MOBO approaches, however, often use multiple independent GP models and evaluate all objectives in a coupled manner, which does not fully fix the problem of cost.
Instead, we can exploit the inherent correlation between outputs, enabling decoupled evaluations that further reduce computational cost and increase sample efficiency while maximizing information gain.
This is especially pertinent for aerodynamic design optimization, as common metrics such as lift and drag can be correlated across operating conditions, and can be extremely costly to compute repeatedly.
Our methodology utilizes a multitask GP model to jointly learn the objectives, constraints, and how they are correlated.
We also propose the use of a two-step decoupling scheme, utilizing a total correlation metric to determine when decoupling is appropriate and mutual information to identify an optimal subset of tasks to evaluate at each step.
We demonstrate that our approach is competitive with or outperforms coupled and decoupled state-of-the-art baselines for synthetic and real-world test cases. When applied to aerodynamic design optimization of a $9-$dimensional NACA~0012 airfoil and a $227-$dimensional NASA Common Research Model, we see reductions of approximately $40\%$ and $66\%$ in the number of expensive Reynolds-averaged Navier-Stokes (RANS) simulations requested by the optimizer, respectively.

\end{abstract}

\section{Introduction}
Aerodynamic shape optimization (ASO) is an integral step in the design process for any aircraft, where intelligently streamlined designs can greatly increase an aircraft's performance.
The utilization of high-fidelity computational fluid dynamics (CFD) and high-performance computing (HPC) for ASO has allowed for a more efficient design process overall.
Still, there is room for improvement in this process, as high-fidelity CFD can become prohibitively expensive for large optimization problems, where many designs need to be simulated.
Practically, these CFD simulations are costly in terms of the computational resources required and wall-clock time they take to complete.
This is especially true when using higher-fidelity simulations, such as Large Eddy Simulation (LES) or Direct Numerical Simulation (DNS), which have become increasingly popular.
In practice, this often causes the computational budget to be a limiting factor for ASO.
Thus, it is desirable to use a sample-efficient optimizer when considering problems of this nature.
The cost problem also becomes increasingly pressing when derivative information is required by the optimizer.
Generally, this gradient information is attained through adjoint methods, which in many cases can incur approximately the same computational cost as the direct solution; each iteration of a gradient-based optimization technique may require double the computational cost of the already expensive CFD solution.
As such, we focus on utilizing a derivative-free surrogate modeling-based approach so that we can significantly reduce the overall cost of ASO without a reduction in performance.
Specifically, we apply Bayesian Optimization (BO), which we discuss in more detail in Section \ref{sec:preliminaries}. It is worth noting that BO with Gaussian process surrogates is well established for their sample efficiency in various problems including contour location~\cite{renganathan2024efficient, renganathan2022multifidelity,renganathan2023camera,renganathan2026surrogate,booth2024actively,booth2025two,booth2025contour,booth2024hybrid,booth2025failure,booth2024actively}, uncertainty quantification~\cite{davis2026bayesian}, multidisciplinary design optimization~\cite{yuan2026remal}, optimal control~\cite{renganathan2021lookahead} and, crucially,
 ASO~\cite{renganathan2021enhanced, plaban2026derivative}.

When conducting ASO, it is also necessary to consider the environments that the proposed aircraft will operate in.
Aircraft operate in dynamic environments that are constantly in flux, both in terms of changing operating conditions and required maneuvers that alter loading and flow interactions.
The standard mission for a commercial aircraft clearly demonstrates this.
The complete mission can be roughly split into five sections: takeoff, climb, cruise, descent, and landing. Cruise is generally the longest section of the flight envelope, so it is most often chosen as the aircraft's operational environment for ASO, although any other segment may also be considered in tandem.
Even under ideal settings, however, cruise is not a single fixed operating condition, but rather is a constantly changing condition.
One reason for this is that fuel burn reduces the weight of the aircraft over time, which causes a cascade of other changes to the cruise's operational environment, such as a change in the required thrust, operating angle of attack, Reynolds number, and Mach number, among other parameters.
Along with this, local air conditions are constantly changing throughout the flight.

A simple and historically common approach is to choose a single representative operating condition to optimize at, essentially assuming that the operating conditions along the cruise segment are constant.
As we have discussed, however, this single-point assumption is flawed and will result in a design that is optimal at only one location while likely being sub-optimal at all other points in the real operational envelope, which is undesirable.
Instead, a more principled approach is to consider multiple discrete operating conditions when conducting ASO, such that the chosen design has near-optimal aerodynamic performance along a larger portion of the flight envelope.
This method of optimizing design for multiple operating conditions has become quite popular.

In this study, we formulate the aerodynamic problems using a finite set of prescribed operating conditions, with a separate objective for each condition. No probability distribution over the operating conditions is assumed. The GP posterior represents epistemic uncertainty about the expensive objective and constraint functions given the available observations. Our decoupling criteria quantify dependence and information transfer under this posterior. Thus, the formulation addresses design tradeoffs across representative conditions without introducing an expectation, risk measure, or chance constraint over uncertain operating inputs.

To further investigate this type of problem, the aerodynamic design optimization
discussion group (ADODG)~\footnote{\url{https://sites.google.com/view/mcgill-computational-aerogroup/adodg}} proposed a set of canonical aircraft optimization test problems that utilize three and nine cruise points.
If we are to reasonably assume that the objectives are in conflict with each other --- which is to say that a design that is optimal at one cruise condition is sub-optimal at another --- then the solution to this problem is actually a set of multiple designs, as defined by \textit{Pareto optimality}, which we will discuss in detail later.
Here, the ADODG proposes optimizing with a scalarization technique, combining the objectives from each operating condition using a weighted average.
This technique is called "multi-point" optimization, and transforms the problem into a single-objective optimization problem.
A major downside of the multi-point technique is that it requires some arbitrary pre-defined set of weights to be input, which requires some domain knowledge.
The common intuition for weight selection is to consider one "nominal" condition to give the highest weight, and to give subsequently smaller weights to the "off-design" conditions, which are seen as less important or less representative.
The choice of these weights will inevitably affect the final solution; thus, they must be chosen carefully.
In practice, we argue that this is undesirable and impractical.
Another downside of the multi-point scheme is that it only identifies a single optimal point per set of weights.
In this manner, multi-point schemes are inefficient, requiring many repetitions at multiple weights to recover the full set of optimal designs.
Further, this multi-point scheme requires that the given weights are all positive in order to always yield an optimal solution, which inherently means that the multi-point formulation can only recover sections of the solution set that are convex~\cite{bachman2026bayesian,carlson2025multiobjective}.
For general non-convex problems, these linear scalarizations cannot recover concave regions of the solution front.

We instead propose using true simultaneous multiobjective optimization for ASO, which locates the entire set of optimal designs in a single pass, and can handle non-convex regions of the set.
Specifically, we consider a problem with $K$ objectives subject to $C$ constraints:
\begin{equation}
\begin{aligned}
\max_{x \in \mathcal{X}} \quad & \{ f_1(x), f_2(x), \dots, f_K(x) \} \\
\text{s.t.} \quad
& c_i(x) = 0, \quad i \in \mathcal{E} \\
& c_i(x) \geq 0, \quad i \in \mathcal{I},
\end{aligned}
\end{equation}
where $x \in \mathcal{X} \subset \mathbb{R}^{d}$ is the design variable, $f_k : \mathcal{X} \rightarrow \mathbb{R}, \quad \forall k = 1, \dots, K$ are the objectives, and $c_i : \mathcal{X} \rightarrow \mathbb{R}$ are the constraints. $\mathcal{E}$ and $\mathcal{I}$ are disjoint sets of indices for equality and inequality constraints, respectively, with $\mathcal{E} \cup \mathcal{I}=\{1,\ldots,C\}$. Inequality constraints are expressed as signed margins that are nonnegative when satisfied; for example, $g(x)\geq b$ is written as $c_i(x)=g(x)-b\geq0$. We denote the total number of objective and constraint tasks by $T=K+C$ and their index set by $\mathcal{T}=\{1,\ldots,T\}$.
Here, our objectives and constraints are obtained by running high-fidelity CFD simulations at each of the chosen operating conditions, which can be evaluated independently.
Our goal in this optimization problem is to find the set of \textit{Pareto} optimal solutions that \textit{dominate} all other solutions.
Let $f(x) = \big[f_1(x), \ldots, f_K(x)\big]^\top$; a solution $f(x)$ Pareto dominates a different solution $f(x')$ when $ f_k(x) \ge f_k(x'), \forall k = 1,\ldots,K$ and $\exists k \in {1,\ldots,K}$ such that $ f_k(x) > f_k(x')$.
We denote Pareto dominance as $f(x) \succ f(x')$. The set $\mathcal{Y}^* = { f(x) : \nexists x' \in \mathcal{X} : f(x') \succ f(x) }$ of non-dominated solutions is called the \textit{Pareto Frontier}, while the set of corresponding inputs, $\mathcal{X}^* = { x \in \mathcal{X}   : f(x) \in \mathcal{Y}^* }$, is called the \textit{Pareto Set}.
Each of these non-dominated solutions in the Pareto Frontier represents an optimal aircraft design that a designer can choose.
The quality of these designs in the Pareto Frontier can be quantified using the monotonically increasing hypervolume (HV) indicator, which is the $K$-dimensional Lebesgue measure, $\lambda$, of the region
between the Pareto Frontier and a reference point $r \in \mathbb{R}^K$. For the same reference point, a higher HV represents a better approximation of the true Pareto Frontier, and thus higher-quality designs. This HV metric is also used to determine convergence for a multiobjective optimizer.

Although this method of ASO that utilizes multiple representative operating conditions is preferable to generate more optimal designs over the entire flight envelope when compared to single-point methods, it comes with a significant increase in cost that must also be addressed.
With each new operating condition, we are adding a new objective to the optimization problem, which traditionally requires an extra query of an expensive CFD simulation at each iteration of the optimizer.
As previously stated, however, these objectives can be queried independently of each other, and thus can be \textit{decoupled}, evaluating only a subset of objectives at each iteration.
In this manner, we are able to substantially decrease the computational cost required to run a complete aerodynamic optimization loop.
By decoupling, we alter the problem at each step, as we not only have to identify a new design, but also the set of objectives and constraints to evaluate said design on.

\begin{figure}[t]
    \centering
    \includegraphics[width=1\linewidth]{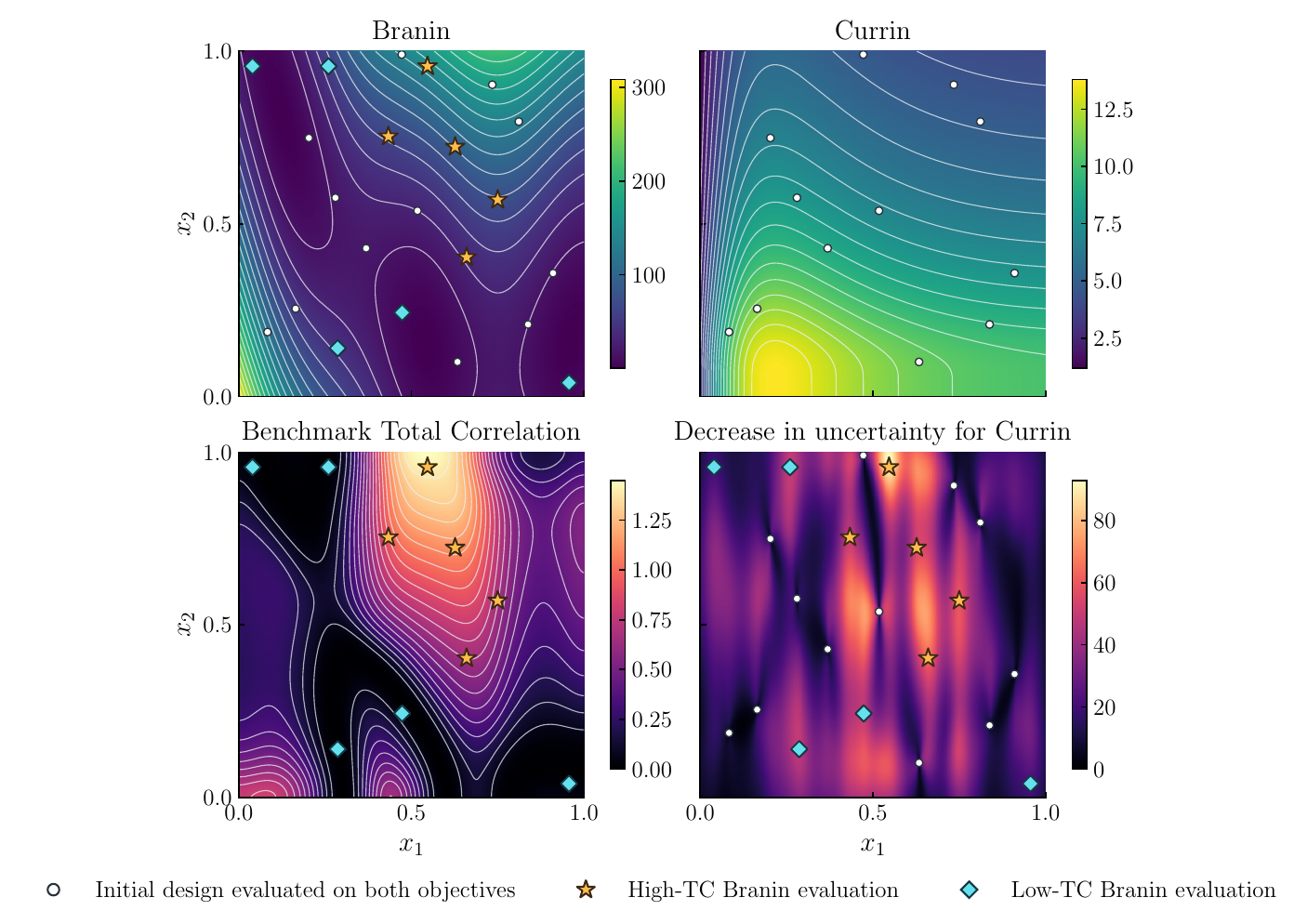}
    \caption{Decoupled evaluation on the Branin--Currin benchmark.
    Yellow stars are decoupled Branin acquisitions at high total correlation locations, while light blue diamonds are in low total correlation regions. The lower-right
    plot shows the percentage decrease in the Currin posterior variance after
    the MTGP incorporates all ten Branin evaluations. Notice that even though Currin was never observed, its posterior predictions are updated, and that star locations where the TC was higher correspond to greater decreases in uncertainty for the Currin posterior.}
    \label{fig:mtgp-decoupling-bc}
\end{figure}

A small selection of recent multiobjective Bayesian optimization (MOBO) research has explored the use of decoupling to increase sample efficiency, but each method has drawbacks that we intend to address.
Primarily, information-theoretic entropy-based approaches have been extended into the decoupled setting. These include Predictive Entropy Search (PESMO) \cite{hernandez2016predictive}, Max-value Entropy Search (MESMO) \cite{belakaria2019MESMO}, Joint Entropy Search (JESMO) \cite{NEURIPS2022_4086fe59}, and Pareto Frontier Entropy Search (PFES) \cite{suzuki2020PFES}. Of these methods, PESMO, MESMO, and JESMO decouple through the use of approximations and decompositions to their respective acquisition functions, while PFES decouples using cost-awareness. In some instances, each of the entropy-based methods also uses cost-aware decoupling.
A second category of decoupled MOBO methods consists of knowledge gradient approaches, which include Hypervolume Knowledge Gradient (HVKG) \cite{daulton2023hypervolume} and Cost-weighted Multi-Objective Knowledge Gradient (C-MOKG) \cite{buckingham2025knowledge}. Both knowledge gradient-based methods inherently use cost to decouple objective evaluations.
Lastly, FlexiBO \cite{iqbal2023flexibo} does not fit neatly into either of these two categories, and decouples based on uncertainty reduction in the hypervolume along with cost-awareness.
Here, we note that cost-based decoupling is the most common technique, which comes with some significant drawbacks. First, cost-based methods require the cost of evaluating each objective to be different. Under uniform costs for all objectives, there may be no benefit of decoupling in this manner. This is particularly pertinent in the case of ASO, where we generally use the same quality simulation for each operating condition; thus, the costs are approximately the same for each objective. Second, the assignment of the cost values is arbitrary in nature with no verifiable best practice for cost selection. Further, it is possible to see widely disparate performances based on the selection of these costs, with some methods being particularly sensitive, which is an undesirable quality \cite{daulton2023hypervolume}.
Many of these methods also have yet to be extended to the constrained setting, as they do not consider decoupling of constraint evaluations.
The decoupling of constraints can be particularly advantageous in ASO, as we often have to run extra simulations for their observation. %
Finally, none exploit the inherent statistical correlations between the objectives, in that they model each objective with independent Gaussian Processes (GP), and rely on cost for decoupling.

We propose that choosing tasks based on the correlation between objectives and constraints is a more principled way to increase sample efficiency while maximizing information gain.
This is particularly important for ASO, as not only are the aerodynamic coefficients highly correlated, such as lift and drag, but we also posit that there is a strong latent correlation between the performance of the aircraft at different operating conditions.
This is particularly true for the canonical ASO formulations that utilize a nominal condition with several off-design points, as the off-design conditions are essentially nearby perturbations of the nominal condition.
Thus, by modeling this inherent correlation, we can make an informed decision on when and where to decouple evaluations, which can substantially reduce overall optimization cost while maintaining design quality.
This can best be done through the use of Multitask Gaussian Process (MTGP) models~\cite{renganathan2026learning, adhikary2026adaptive,yuan2026remal}, which jointly learn each output and the cross-output correlations between them, thus modeling statistical correlation \cite{bonilla2007multi}.
By jointly learning in this manner, observing only a subset of the outputs inherently updates the predictions of the unevaluated set of outputs, as demonstrated in Figure \ref{fig:mtgp-decoupling-bc}. We leverage this as a strength to improve decoupled acquisitions.
These cross-output correlations that are inherent to MTGP models make them difficult to implement with each of the previously identified methods. This is because each assumes that the outputs are independent in nature and thus makes a series of approximations and factorizations to construct its acquisition function in closed form. The introduction of an MTGP into the fray would turn these acquisition functions into difficult integrals that are computationally intractable in practice.

In this manner, we are interested in extending recent work on Pareto optimal Thompson sampling (qPOTS) \cite{renganathan2023qpots,renganathan2026qpots, renganathan2026learning} into the decoupled environment, as it replaces acquisition integration with optimization over posterior sample path draws. This is much more computationally feasible in practice, as drawing sample paths from MTGP models is simple. When applied to ASO, we believe that this method will identify aerodynamically optimal designs at a substantially lower cost, further improving the design process.
Our main contributions are as follows:

\begin{enumerate}
  \item We introduce $q\texttt{POTS-DOE}$: ``batch Pareto optimal Thompson sampling with decoupled oracle evaluations,'' an MTGP-based extension of qPOTS \cite{renganathan2023qpots} for constrained MOBO with partial objective and constraint observations under uniform costs.
  \item We propose a two-stage decoupling mechanism: a total correlation-based threshold to determine whether we should decouple at a given design point, and a Gaussian mutual-information metric to determine the optimal subset of objectives and constraints to evaluate.
  \item We demonstrate improved hypervolume performance and reduced computational cost on tests at multiple cruise conditions for the transonic NACA~0012 and NASA Common Research Model.
\end{enumerate}

The rest of the paper is organized as follows. In Section \ref{sec:preliminaries} we formally introduce our multiobjective optimization problem of interest. In Section \ref{sec:method} we present our overall methodology, and in Section \ref{sec:experiments} we provide details on our experiments and discuss results. Finally, we conclude in Section \ref{sec:conclusion} with an outlook for future work.

\section{Preliminaries}
\label{sec:preliminaries}
\subsection{Bayesian Optimization}
As previously mentioned, the objectives are expensive to evaluate, so we focus on Bayesian Optimization, as it is a sample-efficient method that does not require the computation of gradients. In BO, we construct Gaussian Process surrogate models for the objectives, which are much cheaper to query. First, we place a GP prior on the oracle, $f(x) \sim \mathcal{GP}(0,k(x,\cdot))$, where $k(\cdot,\cdot): \mathcal{X} \times \mathcal{X}\to \mathbb{R}+ $ denotes the \textit{covariance} function (or \textit{kernel}). Here, observations are modeled as $y_i=f(x_i)+\epsilon_i $ for all $i=1,\dots,n$, where $\epsilon_i$ is zero-mean Gaussian noise with an unknown variance, $\tau^2$. We then use an initial dataset, $\mathcal{D}_n=\{x_i,y_i,\tau^2\}_{i=1}^n$, to fit a posterior GP. This gives the following conditional posterior distribution:
\begin{equation}
\begin{aligned}
Y(\mathbf{x})|\mathcal{D}_n,\mathbf{\Omega}\sim\mathcal{GP}(\mu_n(\mathbf{x}),\sigma_n^2(\mathbf{x})),\\
   \mu_n(\mathbf{x})=\mathbf{k}_n^\top[\mathbf{K}_n+\tau^2\mathbf{I}]^{-1}\mathbf{y}_n,\\
   \sigma_n^2(\mathbf{x})=k(\mathbf{x},\mathbf{x})-\mathbf{k}_n^\top[\mathbf{K}_n+\tau^2\mathbf{I}]^{-1}\mathbf{k}_n,
\end{aligned}
\end{equation}
where $\mathbf{\Omega}$ are the GP hyperparameters, $\mathbf{k}_n\equiv k(\mathbf{x},X_n)$ is the vector of covariances between point $\mathbf{x}$ and all other observations in $\mathcal{D}_n$, $
\mathbf{K}_n\equiv k(X_n,X_n)$ is the covariance matrix over the observations, $\mathbf{I}$ is the identity matrix, and $\mathbf{y}_n$ is the vector of outputs. The observation sites are $X_n=[\mathbf{x}_1,\dots,\mathbf{x}_n]\in \mathbb{R}^{n\times d}$. We then must choose a new point to evaluate at by constructing an acquisition function to measure the quality of a candidate point. A typical acquisition function is of the form $\alpha(\mathbf{x})=\mathbb{E}_{Y|\mathcal{D}_n}[u(Y(\mathbf{x}))]$, where $u$ is a utility function built on the GP posterior, $Y(\mathbf{x})$. An inexpensive inner optimization of this acquisition function gives the new design point. The surrogate models are subsequently updated with observations at these locations, and the process repeats until a suitable convergence metric is met or the evaluation budget expires.
For MOBO, the process is much the same, but we fit one GP per objective and constraint or fit a single MTGP, which we will discuss shortly.

\subsection{Thompson Sampling}
Thompson Sampling (TS) is an alternative strategy for acquiring new candidate locations without the construction of an acquisition function by selecting locations according to the probability that they are optimal. For single-objective optimization, TS selects points according to the distribution:
\begin{equation}
\begin{split}
p_{\mathbf{x}^*}(\mathbf{x}) =& \int p_{\mathbf{x}^*}(\mathbf{x} \mid Y) p(Y \mid \mathcal{D}_n) dY
= \int \delta\left(\mathbf{x} - \arg\max_{\mathbf{x} \in \mathcal{X}} Y(\mathbf{x})\right) p(Y \mid \mathcal{D}_n) dY,
\end{split}
\label{eqn:ts}
\end{equation}
where $\mathbf{x}^*$ is the maximizer of the objective function, and $\delta$ is the Dirac delta function. Sampling from this distribution corresponds to drawing a sample path from the GP posterior and finding its maximizer. In this manner, the posterior sample path itself is analogous to an acquisition function.

\subsection{Multitask Gaussian Process Models}
For MTGP models, each input, $\mathbf{x}\in \mathbb{R}^d$, gives a vector-valued output of dimension $T=K+C$, including all objective and constraint tasks. We define this output as:
\begin{equation}
    \mathbf{Y}(\mathbf{x})=[Y_1(\mathbf{x}),\dots,Y_T(\mathbf{x})]^\top\in\mathbb{R}^T,
\end{equation}
where $Y_t(\mathbf{x})$ is the function for task $t\in\mathcal{T}$. An MTGP assumes that this vector of outputs is jointly Gaussian \cite{bonilla2007multi}. We define the MTGP as follows:
\begin{equation}
    \mathbf{Y}(\mathbf{x})\sim \mathcal{MTGP}(\mathbf{\mu}(\mathbf{x}),\mathbf{K}(\mathbf{x},\mathbf{x'})),
\end{equation}
where $\mathbf{\mu}(\mathbf{x})\in \mathbb{R}^T$ is the mean vector and $\mathbf{K}(\mathbf{x},\mathbf{x'})=\text{cov}(\mathbf{Y}(\mathbf{x}),\mathbf{Y}(\mathbf{x'}))\in\mathbb{R}^{T\times T}$ is a matrix-valued kernel that encodes the input similarities and the inter-task correlations.
For fully coupled observations, we write the inputs to the MTGP as $\mathbf{X}=[\mathbf{x}_1,\dots,\mathbf{x}_n]^\top$ and the stacked output vector as $\mathbf{y}=[\mathbf{Y}(\mathbf{x}_1)^\top,\dots,\mathbf{Y}(\mathbf{x}_n)^\top]^\top\in \mathbb{R}^{nT}$.
Thus we have that $\mathbf{y}\sim\mathcal{N}(\mathbf{m},\Sigma)$, where $\mathbf{m}=[\mathbf{\mu}(\mathbf{x}_1)^\top,\dots,\mathbf{\mu}(\mathbf{x}_n)^\top]^\top$ and $\Sigma\in\mathbb{R}^{nT\times nT}$ is a block covariance matrix with $T\times T$ blocks, such that $\Sigma_{ij}=\mathbf{K}(\mathbf{x}_i,\mathbf{x}_j):i,j\in\{1,\dots,n\}$.
For the matrix-valued kernel, $\mathbf{K}(\mathbf{x},\mathbf{x}')$, we use the \textit{intrinsic coregionalization model} (ICM), $\mathbf{B}k(\mathbf{x},\mathbf{x}')$, where $k(\cdot,\cdot)$ is a scalar kernel over the inputs and $\mathbf{B}\in\mathbb{R}^{T\times T}$ is a positive semi-definite coregionalization matrix that captures the inter-task correlations \cite{bonilla2007multi}.
Thus, the MTGP allows us to not only model input covariance, but also the statistical relationships between the tasks themselves. This instance of the MTGP also allows us to train the model on different inputs for each task, which allows for decoupled evaluations.
Given the appropriate background, we now present our method.

\section{Methodology}
\label{sec:method}
\subsection{qPOTS-DOE: Batch Pareto Optimal Thompson Sampling with Decoupled Oracle Evaluations}
Our method extends qPOTS \cite{renganathan2023qpots} to decoupled evaluations to reduce computational cost by exploiting correlation between outputs. The original formulation describes separate GP models for the objective and constraint tasks, although qPOTS also supports MTGP surrogates. Here, we fit a single MTGP for all $T=K+C$ tasks to capture the inter-task correlations used for decoupling. The fully coupled qPOTS baseline in our experiments also uses an MTGP, but evaluates all tasks at each acquired design. We define the joint output vector as:
\begin{equation}
    \mathbf{Y}_{1:T}(\mathbf{x})\equiv[Y_1(\mathbf{x}),\dots,Y_K(\mathbf{x}),Y_{K+1}(\mathbf{x}),\dots,Y_T(\mathbf{x})]^\top.
\end{equation}
Here, we note that for each $i=1,\dots,C$, $Y_{K+i}$ corresponds to the posterior task for constraint $c_i$, while for each $j=1,\dots,K$, $Y_{j}$ corresponds to the posterior task for objective $j$. The joint conditional multitask posterior is thus:
\begin{equation}
    \mathbf{Y}_{1:T}(\cdot)|\mathcal{D}_n^{1:T},\Omega\sim\mathcal{MTGP}(\mathbf{\mu}_n(\cdot),\mathbf{\Sigma}_n(\cdot,\cdot)),
\end{equation}
where
\begin{equation}
    [\mathbf{\Sigma}_n(\mathbf{x},\mathbf{x}')]_{ij}=\text{cov}(Y_i(\mathbf{x}),Y_j(\mathbf{x}')|\mathcal{D}_n^{1:T},\Omega), \qquad i,j\in\mathcal{T}.
\end{equation}
Here, $\Omega$ are the hyperparameters for the MTGP model, and $\mathcal{D}_n^{1:T}$ contains the available observations for all tasks, which may be observed at different inputs. We learn the objectives and constraints together, and maintain the posterior cross-covariances between objective and constraint tasks. The posterior task functions define the feasible region as
\begin{equation}
    \mathcal{X}_\mathbf{Y}^\text{feas}=\left\{\mathbf{x}\in\mathcal{X}:\begin{aligned}
    Y_{K+i}(\mathbf{x})&=0, && i\in\mathcal{E},\\
    Y_{K+i}(\mathbf{x})&\geq0, && i\in\mathcal{I}
    \end{aligned}\right\}.
\end{equation}
qPOTS then chooses points according to the probability that they are optimal, which is done by extending TS into the multiobjective environment. It draws from the distribution:
\begin{equation}
    p_{X^*}(\mathbf{x})=\int\delta\left(\mathbf{x}-\arg\max_{x\in\mathcal{X}_\mathbf{Y}^\text{feas}}\{Y_1(\mathbf{x}),\dots,Y_K(\mathbf{x})\}   \right) p(\mathbf{Y}_{1:T}|\mathcal{D}_n^{1:T})d\mathbf{Y}_{1:T},
\end{equation}
where $d\mathbf{Y}_{1:T}\equiv dY_1\dots dY_T$. As in the original TS formulation, we can equivalently draw a random sample path from the multitask GP posterior as follows:
\begin{equation}
    \mathbf{Y}_{1:T}(\cdot,\omega)=\mathbf{\mu}_n+\mathbf{\Sigma}_n^{1/2}(\cdot)Z(\omega), \qquad Z(\omega)\sim\mathcal{N}(0,I).
\end{equation}
Given this sample path, we can then filter the sampled design space to only include the feasible region and maximize to get the new candidate points:
\begin{equation}
    X^*=\arg\max_{\mathbf{x}\in \mathcal{X}_\omega^\text{feas}}\{ Y_1(\mathbf{x},\omega),\dots,Y_K(\mathbf{x},\omega)\},
\end{equation}
where the feasible sampled design space is:
\begin{equation}
    \mathcal{X}_\omega^\text{feas}=\left\{\mathbf{x}\in\mathcal{X}:\begin{aligned}
    Y_{K+i}(\mathbf{x},\omega)&=0, && i\in\mathcal{E},\\
    Y_{K+i}(\mathbf{x},\omega)&\geq0, && i\in\mathcal{I}
    \end{aligned}\right\}.
\end{equation}
This inner optimization problem is cheap in practice, and is solved with NSGA-II, an evolutionary algorithm \cite{deb2002fast}.

From the predicted Pareto set, $X^*$, we select a batch of $q$ points, such that each point in a batch is Pareto optimal with respect to the sampled posterior path. We select these points according to a maximin distance criterion. Let $\gamma(\cdot, \cdot): \mathbb{R}^d \times \mathbb{R}^d \to \mathbb{R}_+$ denote the Euclidean distance. The batch of $q$ new points is chosen as follows:
\begin{equation}
    \begin{split}
        \mathbf{x}_{n+1} &\in \arg\max_{{\mathbf{x}}^* \in X^*} \min_{\mathbf{x}_i \in X_n} \gamma(\mathbf{x}^*, \mathbf{x}_i), \\
        \mathbf{x}_{n+2} &\in \arg\max_{{\mathbf{x}}^* \in X^*} \min_{\mathbf{x}_i \in X_n \cup \{\mathbf{x}_{n+1}\}} \gamma(\mathbf{x}^*, \mathbf{x}_i), \\
        \vdots \\
        \mathbf{x}_{n+q} &\in \arg\max_{{\mathbf{x}}^* \in X^*} \min_{\mathbf{x}_i \in X_n \cup \{\mathbf{x}_{n+1}, \ldots, \mathbf{x}_{n+q-1}\}} \gamma(\mathbf{x}^*, \mathbf{x}_i).
    \end{split}
    \label{eqn:maximin}
\end{equation}
Once a batch of new locations is chosen, we decide if evaluations at these locations should be decoupled.

\subsection{Total Correlation}
By using MTGPs, we can model the statistical dependence among all $T=K+C$ objective and constraint tasks for principled decoupling. At a given input, $\mathbf{x}$, the predictive distribution is Gaussian, $\mathbf{Y}(\mathbf{x})|\mathcal{D}\sim\mathcal{N}(\mathbf{\mu}(\mathbf{x}),\Sigma(\mathbf{x}))$, where $\Sigma(\mathbf{x})\in\mathbb{R}^{T\times T}$ is the predictive covariance matrix across all tasks at that location. Thus, we can write the full correlation matrix:
\begin{equation}
    \mathbf{R}(\mathbf{x})=\mathbf{D}(\mathbf{x})^{-\frac{1}{2}}\Sigma(\mathbf{x})\mathbf{D}(\mathbf{x})^{-\frac{1}{2}}, \qquad \mathbf{D}(\mathbf{x})=\operatorname{diag}(\Sigma_{11}(\mathbf{x}),\ldots,\Sigma_{TT}(\mathbf{x})).
\end{equation}
In order to determine if decoupling is warranted at a given $\mathbf{x}$ location, we desire a single scalar value that represents the overall dependence among all $T$ tasks at that location. We use the \textit{total correlation} (TC) metric (also called \textit{multi-information}) \cite{williams1998prediction,cover1999elements} to fulfill this purpose. TC is defined as
\begin{equation}
\text{TC}(\mathbf{x})\triangleq D_{KL}\left( p(\mathbf{Y}(\mathbf{x})\mid\mathcal{D})  \;\middle\Vert\;  \prod_{t=1}^T p(Y_t(\mathbf{x})\mid\mathcal{D})         \right),
\end{equation}
and measures how far the joint predictive distribution across the tasks deviates from the product of its task-wise marginals. It can be equivalently written in terms of entropy,
\[
\text{TC}(\mathbf{x})=\sum_{t=1}^T H(Y_t(\mathbf{x})\mid\mathcal{D})-H(\mathbf{Y}(\mathbf{x})\mid\mathcal{D}).
\]
Thus, $\text{TC}(\mathbf{x})\geq 0$ and $\text{TC}(\mathbf{x})= 0$ if and only if the predictive distributions of the tasks are independent at the given $\mathbf{x}$. For a nonsingular Gaussian predictive distribution, we can rewrite TC in closed form in terms of the predictive covariance matrix, $\Sigma$:
\begin{equation}
    \text{TC}(\mathbf{x})=\frac{1}{2}\log\frac{|\mathbf{D}(\mathbf{x})|}{|\Sigma(\mathbf{x})|}=\frac{1}{2}\log\frac{\prod_{t=1}^T\Sigma_{tt}(\mathbf{x})}{|\Sigma(\mathbf{x})|}=-\frac{1}{2}\log|\mathbf{R}(\mathbf{x})|,
\end{equation}
where $|\Sigma(\mathbf{x})|=|\mathbf{D}(\mathbf{x})||\mathbf{R}(\mathbf{x})|$. Thus, our total correlation metric depends only on the structure of the predictive covariance matrix across the tasks and not its magnitudes.

We use this TC metric with a threshold or gating technique to determine whether decoupling is warranted at a candidate $\mathbf{x}$ location. If $\tau > 0$ is a threshold set by the user, then $q\texttt{POTS-DOE}$ decouples at $\mathbf{x}$ when $\text{TC}(\mathbf{x})\geq\tau$. We use $\tau=10^{-6}$ in all reported $q\texttt{POTS-DOE}$ experiments. As $\tau \to \infty$, the method no longer chooses to decouple, and defaults to joint evaluations of all tasks. Essentially, we use TC to quantify how correlated the tasks are, and decouple only when this correlation value is above an acceptable limit. This technique assumes that highly correlated tasks will benefit the most from decoupled evaluations, as a higher TC represents a larger amount of information that can be transferred between tasks. Once a candidate has been chosen, and the candidate location passes the TC gate, we finally choose an optimal subset of objectives and constraints to evaluate. We discuss this method in the following section.

\subsection{Optimal Subset for Decoupled Evaluation}
For a candidate $\mathbf{x}$ that passes the TC gate, the subset of objectives and constraints to evaluate is selected using an inner optimization problem over all $T$ tasks. Both the task indices and the number of selected tasks are determined by this optimization. Let $S\subseteq\mathcal{T}$ be the selected task indices and $\bar{S}\triangleq\mathcal{T}\setminus S$ their complement. We choose the selected tasks, $\mathbf{Y}_S(\mathbf{x})$, to be maximally informative about the remaining tasks, $\mathbf{Y}_{\bar{S}}(\mathbf{x})$, by solving
\begin{equation}
    \begin{aligned}
    S^*(\mathbf{x})&\in \arg\max_{\substack{S\subseteq\mathcal{T}\\1\leq|S|<T}} I(\mathbf{Y}_S(\mathbf{x});\mathbf{Y}_{\bar{S}}(\mathbf{x})\mid\mathcal{D}),\\
    M^*(\mathbf{x})&=|S^*(\mathbf{x})|,
    \end{aligned}
    \label{eq:subset-selection}
\end{equation}
where $I$ is \textit{conditional mutual information}. Thus, $M^*(\mathbf{x})$ is an outcome of the subset-selection problem and can vary between candidate locations. The implementation enumerates subsets of sizes $1,\ldots,\lfloor T/2\rfloor$: mutual information is symmetric in $S$ and $\bar{S}$, so a complementary subset gives the same information score while requiring at least as many evaluations under uniform task costs.
This criterion selects the task subset that maximizes information about the remaining tasks.
As such, the tasks that are the most informative to all tasks are evaluated the most often.
This process is carried out for all $q$ points in the batch, returning a list of tasks to evaluate each point on, which completes our decoupled evaluation strategy.

\section{Experiments}
\label{sec:experiments}
We now demonstrate our proposed approach, $q\texttt{POTS-DOE}$, on several synthetic test problems and real-world aerodynamic shape optimization problems of varying dimensionality and numbers of objectives and constraints. For the synthetic test problems, we compare $q\texttt{POTS-DOE}$ against four decoupled MOBO approaches, HVKG, PESMO, MESMO, and JESMO, all with uniform costs. We also compare against a fully coupled MTGP-based qPOTS implementation, coupled qLogNEHVI \cite{daulton2020differentiable}, and Sobol sequence sampling as a baseline. For the aerodynamic shape optimization problems, we also compare against Nelder-Mead with weighted scalarizations, and do not consider PESMO or MESMO.

For hypervolume assessment, we combine the partial evaluations selected by $q\texttt{POTS-DOE}$ with evaluations of the remaining objective and constraint outputs at the same acquired designs. Feasibility is checked using these completed constraint vectors, and hypervolume is computed from the feasible, non-dominated objective vectors. Only the optimizer-selected observations are used for surrogate fitting and subsequent acquisitions; the completion values are retained separately for performance assessment. The reported optimizer query counts and CFD-savings comparisons exclude these assessment-only completion evaluations. For the offline CRM case, the remaining outputs are obtained from the precomputed database.

The full code for reproducing the optimization and benchmarking procedures is available at \url{https://github.com/csdlpsu/qpots}.

\subsection{Synthetic and real-world test functions}
As a proof of concept, we first demonstrate how $q\texttt{POTS-DOE}$ performs on the synthetic DTLZ4 \cite{deb2002scalable} (d=5, K=4, C=0) test function and the real-world disc brake problem \cite{tanabe2020easy} (d=4, K=2, C=4). Specifically, we use the implementations of these test functions as defined in BoTorch \cite{balandat2020botorch}.

For all $q\texttt{POTS-DOE}$ and coupled qPOTS experiments, we use MTGP models with an ICM kernel for inter-task correlation and the Mat\'ern $\frac{5}{2}$ kernel for input correlation. Thus, the qPOTS comparison uses the same surrogate model class and candidate-selection strategy, with all $T$ tasks evaluated at each acquired design in the coupled baseline. The other GP-based methods use independent "single-task" GPs, as designed. Each experiment starts with a set of $n=10\times d$ seed points that have been randomly sampled from $\mathcal{X}$, with fully coupled task observations. At each iteration, we utilize a batch size of $q=4$. Each experiment is repeated ten times with the same sequence of random seeds across all methods to ensure a fair comparison. As such, we report statistical mean, maximum, and minimum performances. We compare the performance of each algorithm using the hypervolume metric, as defined previously, against the number of function evaluations. Our implementation is built on GPyTorch \cite{gardner2018gpytorch} and BoTorch \cite{balandat2020botorch}, with MPI4Py \cite{dalcin2021mpi4py} to parallelize repetitions across CPUs.

\begin{figure}[!t]
    \centering

    % Hypervolume histories
    \begin{subfigure}[t]{0.48\textwidth}
        \centering
        \includegraphics[width=\textwidth]{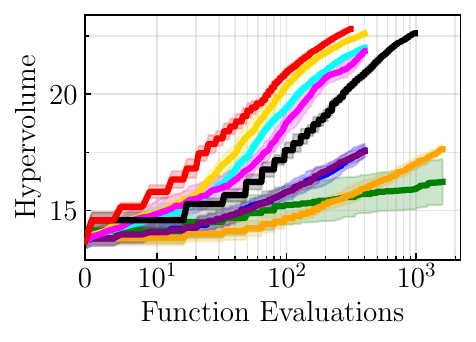}
        \caption{DTLZ4}
        \label{fig:a}
    \end{subfigure}
    \hfill
    \begin{subfigure}[t]{0.48\textwidth}
        \centering
        \includegraphics[width=\textwidth]{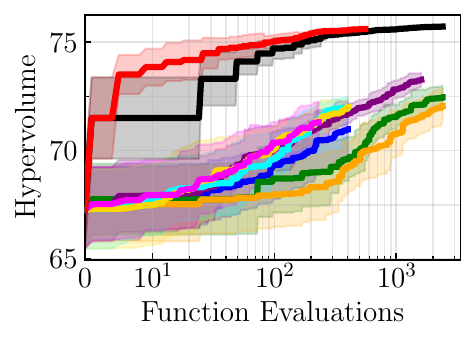}
        \caption{Disc Brake}
        \label{fig:b}
    \end{subfigure}

    \vspace{0.5em}

    % Shared legend for the hypervolume panels
    \includegraphics[width=0.96\textwidth]{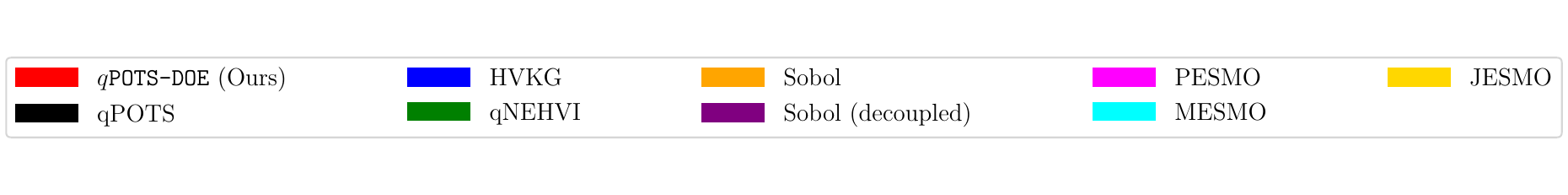}

    \vspace{0.5em}

    % Decoupled evaluations
    \begin{subfigure}[t]{0.8\textwidth}
        \centering
        \includegraphics[width=\textwidth]{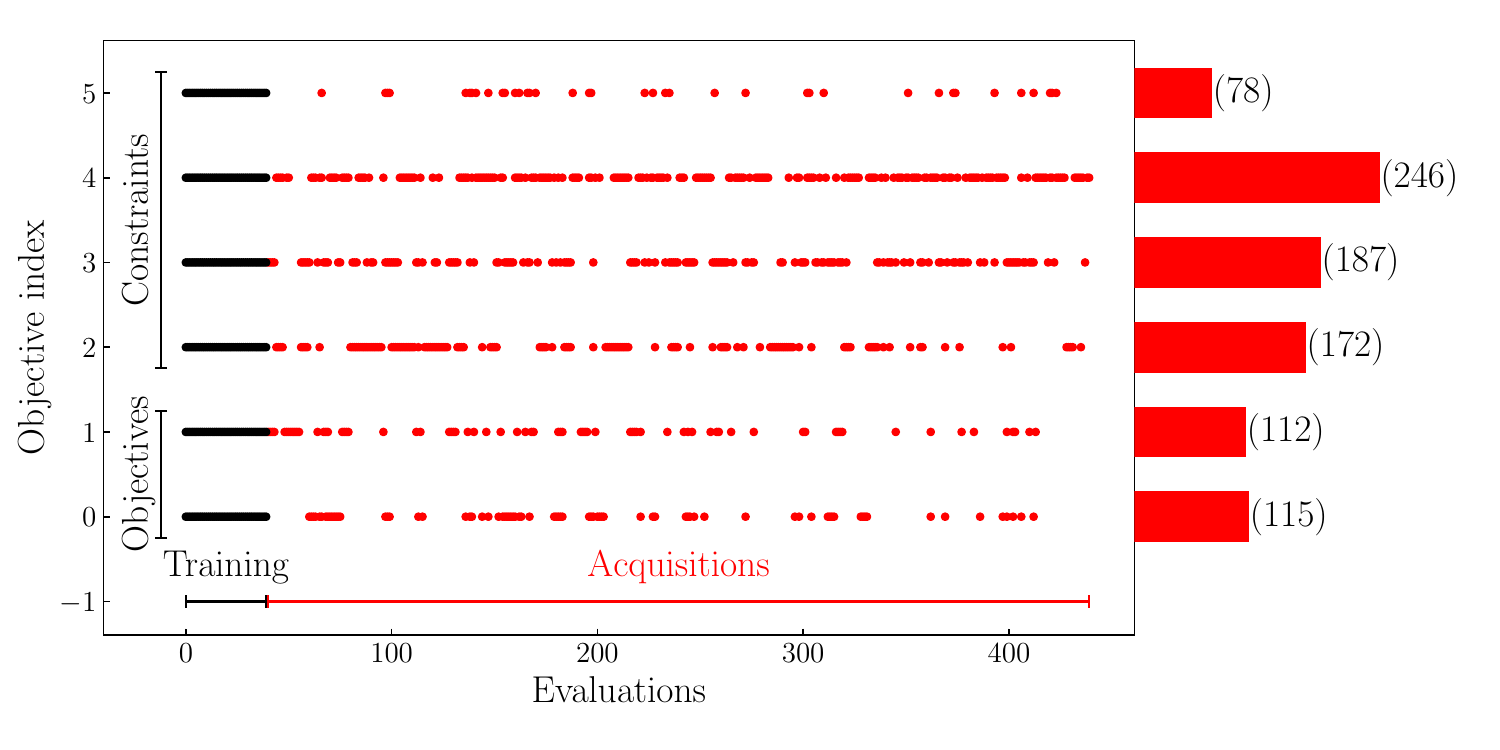}
        \caption{$q\texttt{POTS-DOE}$ decoupled evaluations for the Disc Brake problem}
        \label{fig:decoupled_evals}
    \end{subfigure}

    \caption{Proof-of-concept experiments. In (a) and (b), solid lines show the mean, and the shaded regions span the minimum and maximum over the ten repetitions. In (c), each dot represents an evaluation of an output. Black dots represent initial training evaluations, and red dots represent acquired evaluations. Each output has its total evaluations summed on the right-hand side.}
    \label{fig:synthetics}
\end{figure}

Figures \ref{fig:synthetics}(\subref{fig:a}) and \ref{fig:synthetics}(\subref{fig:b}) demonstrate the results of both experiments.
Note that $q\texttt{POTS-DOE}$ outperforms all other methods in both cases, finding the highest HV set of solutions in the smallest number of output evaluations. Thus, we demonstrate that our method of decoupling can greatly improve performance and computational efficiency.

Figure \ref{fig:synthetics}(\subref{fig:decoupled_evals}) shows how $q\texttt{POTS-DOE}$ picks which objectives and constraints to evaluate at each iteration of the optimizer for the Disc Brake problem. Here, we see that constraint three is evaluated the most, with $246$ evaluations, while constraint four is evaluated the least, with only $78$. These correspond to reductions of $38.5\%$ and $80.5\%$ in evaluations, respectively. If this were a coupled problem, the total number of objective and constraint queries would have been $2400$, while $q\texttt{POTS-DOE}$ only required $910$ queries, a $62\%$ reduction.

\subsection{Aerodynamic Shape Optimization}
\begin{wrapfigure}{r}{0.4\textwidth}
    \centering
    \includegraphics[width=\linewidth]{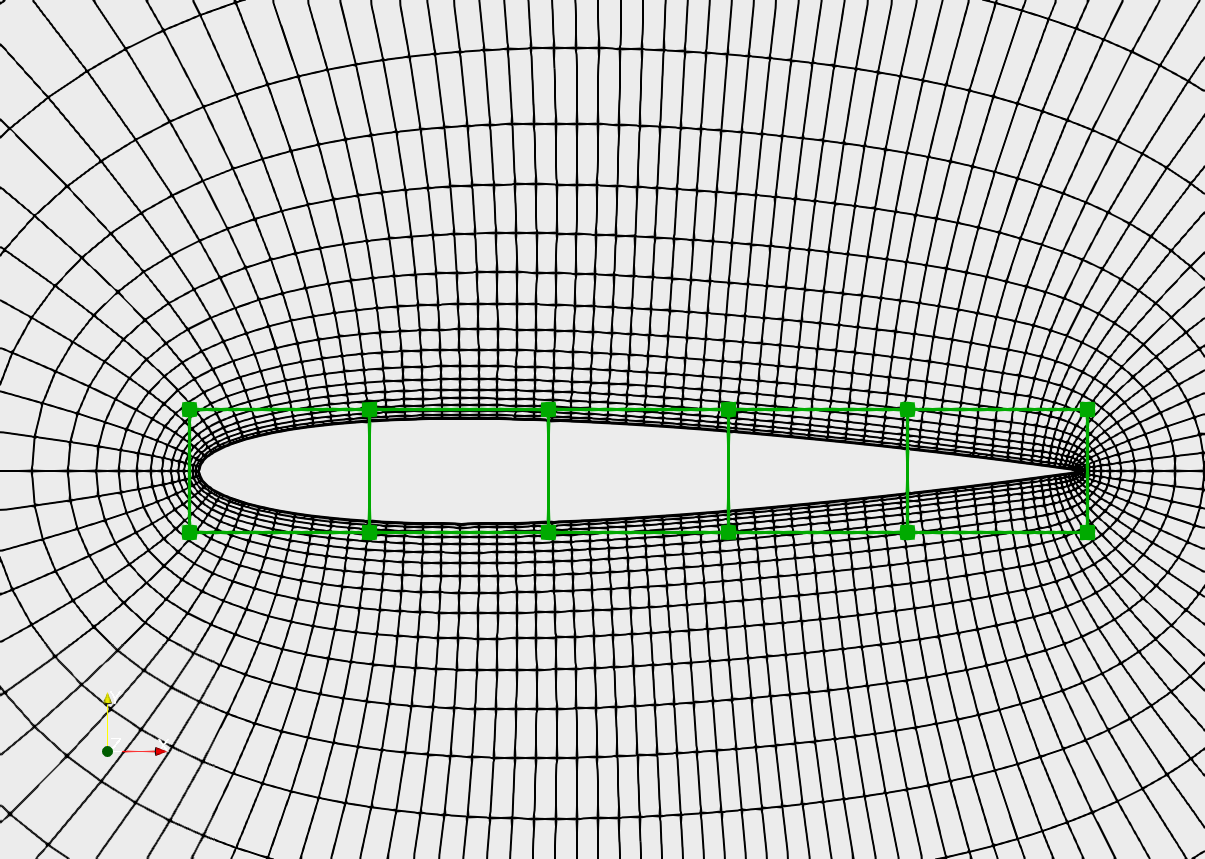}
    \caption{NACA~0012 mesh and FFD control points. Note: leading and trailing edge FFD control points are held fixed.}
    \label{fig:NACA0012_mesh_and_FFD}
\end{wrapfigure}

To demonstrate the computational efficiency of the $q\texttt{POTS-DOE}$ decoupling framework on expensive real-world problems, we conduct aerodynamic shape optimization on the NACA~0012 airfoil and the NASA Common Research Model (CRM). First, we discuss the NACA~0012 experiment. We consider a three-objective ($K=3$) multi-objective optimization problem that has been adapted from the AIAA Aerodynamic Design Optimization Discussion Group's (ADODG) transonic multi-point optimization schemes \cite{Nadarajah2022ADODG}, minimizing the drag coefficient at the operating conditions given in Table \ref{tab:naca0012-operating-conditions}. In the traditional multi-point formulation, operating condition two is considered the "nominal" cruise condition, with the other points being "off-design" conditions that are thus given lesser weights. We instead consider true simultaneous multi-objective optimization without assigning arbitrary weights to each condition.
\begin{table}[htbp]
    \centering
    \caption{Operating conditions for  NACA~0012
    shape optimization. Reynolds numbers are based on the
    reference chord, $c = 1\,\mathrm{m}$.}
    \label{tab:naca0012-operating-conditions}
    \begin{tabular}{ccc}
        \toprule
        Operating point & $M_\infty$ & $Re_c$ \\
        \midrule
        1 & 0.82 & $4.83 \times 10^{6}$ \\
        2 & 0.85 & $5.00 \times 10^{6}$ \\
        3 & 0.88 & $5.18 \times 10^{6}$ \\
        \bottomrule
    \end{tabular}
\end{table}
We utilize the DAFoam \cite{he2020dafoam} open-source package to conduct Reynolds-averaged Navier--Stokes (RANS) simulations over the airfoil using the Spalart--Allmaras turbulence model. The NACA~0012 airfoil mesh consists of approximately $4500$ volumetric elements and is parametrized with a free-form deformation (FFD) box of $12$ control points, shown in Figure \ref{fig:NACA0012_mesh_and_FFD}. The CFD simulations were run on Penn State's Roar Collab supercomputer, each using one compute node with 5 cores and 160 GB of available memory.

For this problem, we consider the following constrained multi-objective optimization problem:
\begin{equation}
\begin{aligned}
    \min_{(\textbf{x},\alpha) \in \mathcal{X}} \quad & \{C_{D1}(\textbf{x},\alpha), C_{D2}(\textbf{x},\alpha),C_{D3}(\textbf{x},\alpha)\} \\
    \text{s.t.} \quad & C_{L1} \geq 0.537 \\ &C_{L2} \geq 0.5 \\ & C_{L3} \geq 0.466 \\ & C_{M2} \geq -0.17 \\ & \text{Area} \geq 0.08 %
    \\ & \text{Max Thickness} \geq 0.12,  %
\end{aligned}
\end{equation}

where $\textbf{x}$ represents the eight movable FFD control points -- keeping the two leading and trailing edge control points fixed -- and $\alpha$ is the angle of attack, such that the problem has nine input dimensions ($d=9$). The FFD control points have vertical deformation bounds of ($-0.04,0.04$), which are defined such that there are no non-physical deformations and so that the CFD solver always converges, while the angle of attack has bounds of ($0, 3.8$) degrees. For initial GP model training, we provide $90$ seed points. Each optimization technique is run for $200$ iterations or until computational memory is fully expended, with three repetitions to establish statistical significance. We run fewer repetitions for the NACA~0012 experiment when compared to the synthetic test functions, as this problem is much more expensive, making more repetitions infeasible. Further, for any real-world or industry application, repetition is impractical.

\begin{figure}[!htbp]
    \centering

    \begin{subfigure}[b]{0.4\textwidth}
        \centering
        \includegraphics[width=\textwidth]{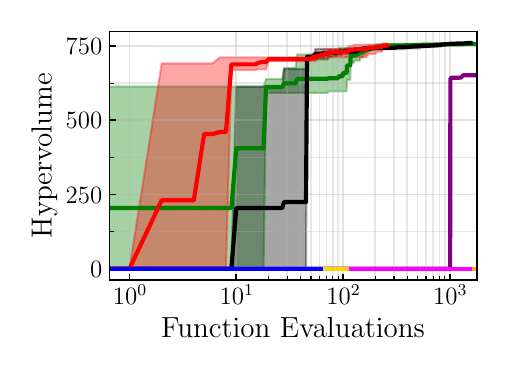}
        \caption{Hypervolume performance}
        \label{fig:Naca_0012_HV}
    \end{subfigure}
    \hfill
    \begin{subfigure}[b]{0.58\textwidth}
        \centering
        \includegraphics[width=\textwidth]{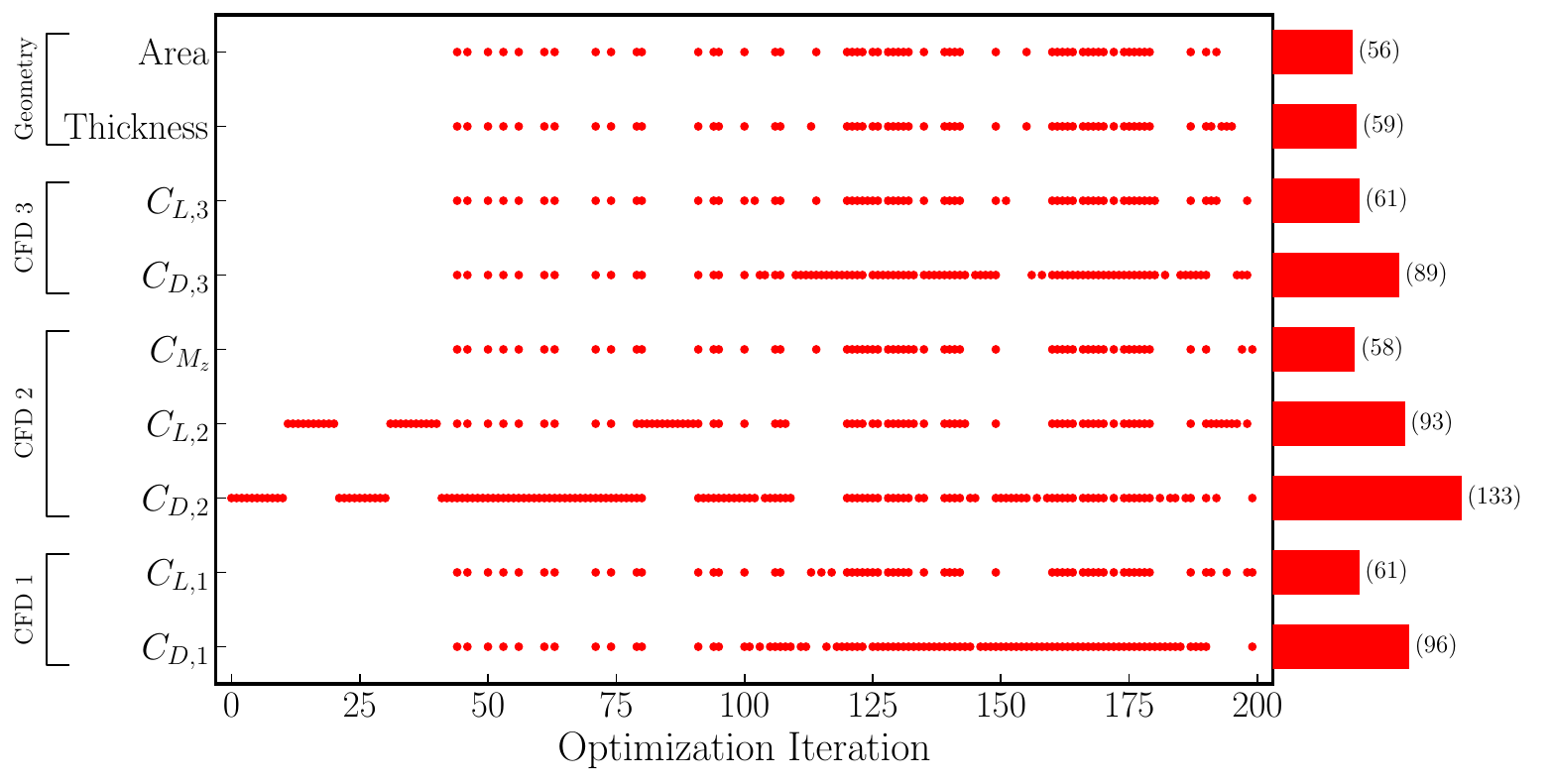}
        \caption{$q\texttt{POTS-DOE}$ decoupled evaluations}
        \label{fig:NACA0012_decoupled_evals}
    \end{subfigure}

    \vspace{0.5em}

    \includegraphics[width=0.96\textwidth]{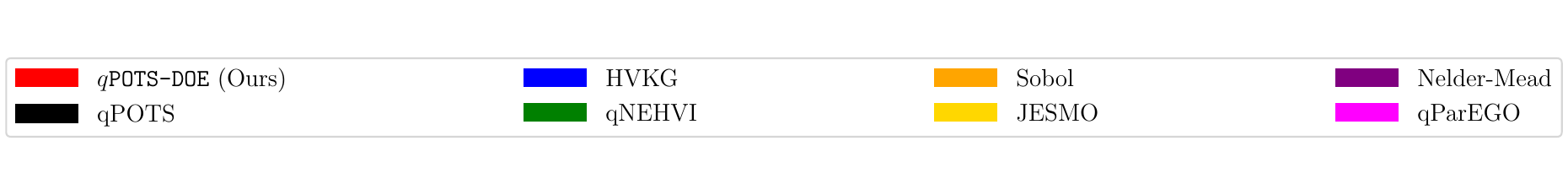}

    \caption{NACA~0012 shape optimization results. In (a), solid lines show the mean, and the shaded regions span the minimum and maximum over three repetitions. Nelder-Mead has no dependence on randomness and thus uses a single repetition. Zero hypervolume indicates that no feasible designs were identified. In (b), each dot represents an evaluation of that output at the given iteration. The total number of acquisitions for each output is tallied on the right-hand side. The outputs are grouped by the process required to observe them.}
    \label{fig:NACA0012_results}
\end{figure}

Figure \ref{fig:NACA0012_results}(\subref{fig:Naca_0012_HV}) demonstrates hypervolume performance for each tested algorithm for the NACA~0012 experiment. Notably, $q\texttt{POTS-DOE}$ finds a set of feasible non-dominated solutions that are competitive with those of the coupled baseline methods in far fewer function evaluations.
Our proposed method of decoupling also greatly outperforms the other state-of-the-art decoupled methods, HVKG and JESMO, which do not find a feasible set of designs on this problem. The competing decoupled methods also terminate early due to computational memory limits.
This highlights the effectiveness of our method of decoupling, as the optimization performance remains strong while the number of expensive simulations required decreases substantially.

Figure \ref{fig:NACA0012_results}(\subref{fig:NACA0012_decoupled_evals}) illustrates which outputs are evaluated at each iteration for $q\texttt{POTS-DOE}$.
This clearly highlights when our method chooses to decouple and which objectives it determines are most informative at each new design point, based on their correlation.
At first, we make a series of fully decoupled queries, exploiting the outputs of the nominal condition (CFD 2) for maximum information gain.
This corresponds to a sharp increase in the quality of the identified solutions, as seen by the rapid hypervolume increase of $q\texttt{POTS-DOE}$ in Figure \ref{fig:NACA0012_results}(\subref{fig:Naca_0012_HV}).
After this, there are fluctuating decoupled and coupled queries.
Summing the totals on the right, we see that $q\texttt{POTS-DOE}$ only requires $706$ output evaluations, while the coupled methods require $1800$ evaluations.
This corresponds to a reduction of approximately $60.8\%$ of the required output evaluations.
We allow $q\texttt{POTS-DOE}$ to decouple based on outputs, but in reality multiple outputs can be observed from a single simulation.
For example, $C_D, C_L$, and $C_M$ can all be gathered from a single CFD simulation, even if $q\texttt{POTS-DOE}$ does not require a query of all three.
Thus, for this problem, it is more appropriate to consider the computational savings in terms of a reduction in CFD simulations rather than pure outputs.
Here, we note that collecting the geometric constraints does not incur substantial cost relative to the cost of running a full CFD simulation, so we will not consider those queries.

Table \ref{tab:cfd_evaluations} maps optimizer-selected output evaluations to CFD simulation requests. Notably, we see a $38.33\%$ reduction in the number of CFD simulations requested by the optimizer, excluding the assessment-only completion evaluations described in Section \ref{sec:experiments}.
Interestingly, the second operating condition, the nominal condition, is evaluated at a much higher frequency than the off-design conditions.
The prioritization of the nominal condition observations suggests that this condition is the most valuable to the optimization process and to the quality of the surrogate model.
This follows the conventional wisdom and intuition of multi-point optimization schemes, which generally give larger weights to the nominal condition.
Given that our method of decoupling uses mutual information to select which condition to evaluate, this also suggests that the nominal condition is strongly correlated to the off-design points, such that observing this condition will most often give the best updated predictions about the off-design aerodynamic conditions.
Thus, this result suggests that the surrogate model is able to exploit shared information across the operating conditions, reducing the need for full joint evaluations of each operating condition every iteration.
In this manner, our proposed decoupling method adaptively allocates computational resources across operating conditions according to the probability that they are informative, intelligently reducing cost even when there are uniform simulation costs.

\begin{table}[htbp]
    \centering
    \caption{Comparison of optimizer-requested CFD simulations for coupled and decoupled NACA~0012 optimization.}
    \label{tab:cfd_evaluations}
    \begin{tabular}{lccc}
        \hline
        Simulation & Decoupled Evaluations & Coupled  Evaluations & Reduction (\%) \\
        \hline
        CFD 1 & 103 & 200 & 48.50 \\
        CFD 2 & 173 & 200 & 13.50 \\
        CFD 3 & 94  & 200 & 53.00 \\
        \hline
        \textbf{Total} & \textbf{370} & \textbf{600} & \textbf{38.33} \\
        \hline
    \end{tabular}
\end{table}

\begin{figure}[t] %
    \centering
    \includegraphics[width=1.0\textwidth]{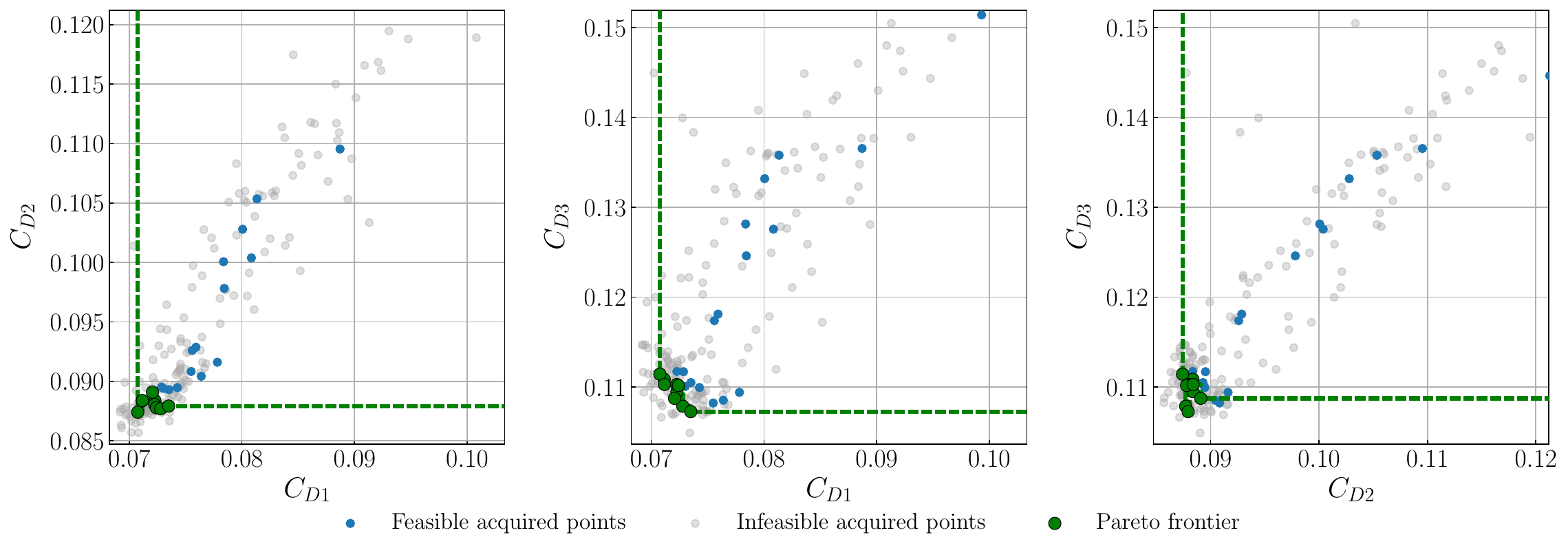}
    \caption{$q\texttt{POTS-DOE}$ NACA~0012 feasible Pareto Frontier and acquired points projected in 2D. The non-dominated points are connected by a step line, shown as a dotted green line, which bounds the dominated region relative to the reference point. Green points are feasible Pareto optimal acquisitions, blue points are feasible acquisitions, and gray points are infeasible acquisitions. Note that the feasible design space is much smaller than the infeasible space.}
    \label{fig:NACA0012_2D_PF}
\end{figure}

Figure \ref{fig:NACA0012_2D_PF} shows the 2D projections of the Pareto Front, including the other feasible and infeasible acquisitions made by the optimizer.
Noticeably, constraints heavily restrict this problem, such that the feasible design space is much smaller.
Still, $q\texttt{POTS-DOE}$ manages to find high-quality feasible designs that have tradeoffs in performance at each operating condition.
The optimizer identifies nine feasible non-dominated designs.
Operating condition one has a range of approximately $27$ counts of drag, while condition two has a range of about $17$ counts, and condition three has a range of about $41$ counts, making it the condition with the largest drag count range across the Pareto Frontier.
Thus, the optimizer identifies a rich Pareto Frontier of designs to choose from that offer moderate drag tradeoffs.
We can better understand the tradeoffs and aerodynamic interpretations of these Pareto optimal designs by investigating the pressure distributions and airfoil shapes of a set of representative designs, as follows.

We specifically look at designs corresponding to the following metrics: minimum $C_{D1}$, minimum $C_{D2}$, minimum $C_{D3}$, and one that balances the tradeoffs among the objectives.
Table \ref{tab:pareto-designs} identifies the performance of each of the identified optimized airfoils and the tradeoffs relative to the other Pareto optimal designs.
Interestingly, there is a single design that has minimum drag for conditions one and two, whereas condition three is naturally in conflict with both.
When considering all conditions together, this validates the assumption that optimality at one condition may not be optimal at another.
In turn, this design has the largest tradeoff in performance in terms of drag counts for condition three.
The design with the lowest $C_{D3}$ has a much smaller drag tradeoff for both conditions.
Thus, using $q\texttt{POTS-DOE}$, we find a rich set of Pareto optimal airfoils for a designer to choose from.
\begin{table}[htbp]
    \centering
    \caption{Selected Pareto designs. Parenthetical values show the increase
    in drag counts relative to the minimum for each objective. The balanced design does not have the lowest drag value for any condition, but has moderate trade-offs for each.}
    \label{tab:pareto-designs}
    \begin{tabular}{lccccc}
        \toprule
        Design & \(\alpha\) (deg)
            & \(C_{D,1}\) & \(C_{D,2}\) & \(C_{D,3}\) \\
        \midrule
        Lowest \(C_{D,1}\) and \(C_{D,2}\)
             & 3.54 & \textbf{0.0707} & \textbf{0.0874} & 0.1114 (+41.69) \\
        Lowest \(C_{D,3}\)
             & 3.69 & 0.0735 (+27.43) & 0.0879 (+5.12) & \textbf{0.1072} \\
        Balanced
             & 3.69 & 0.0722 (+15.14) & 0.0883 (+9.71) & 0.1094 (+22.20) \\
        \bottomrule
    \end{tabular}
\end{table}

\begin{figure}[htbp]
    \centering
    \begin{subfigure}[t]{0.32\linewidth}
        \centering
        \includegraphics[width=\linewidth]{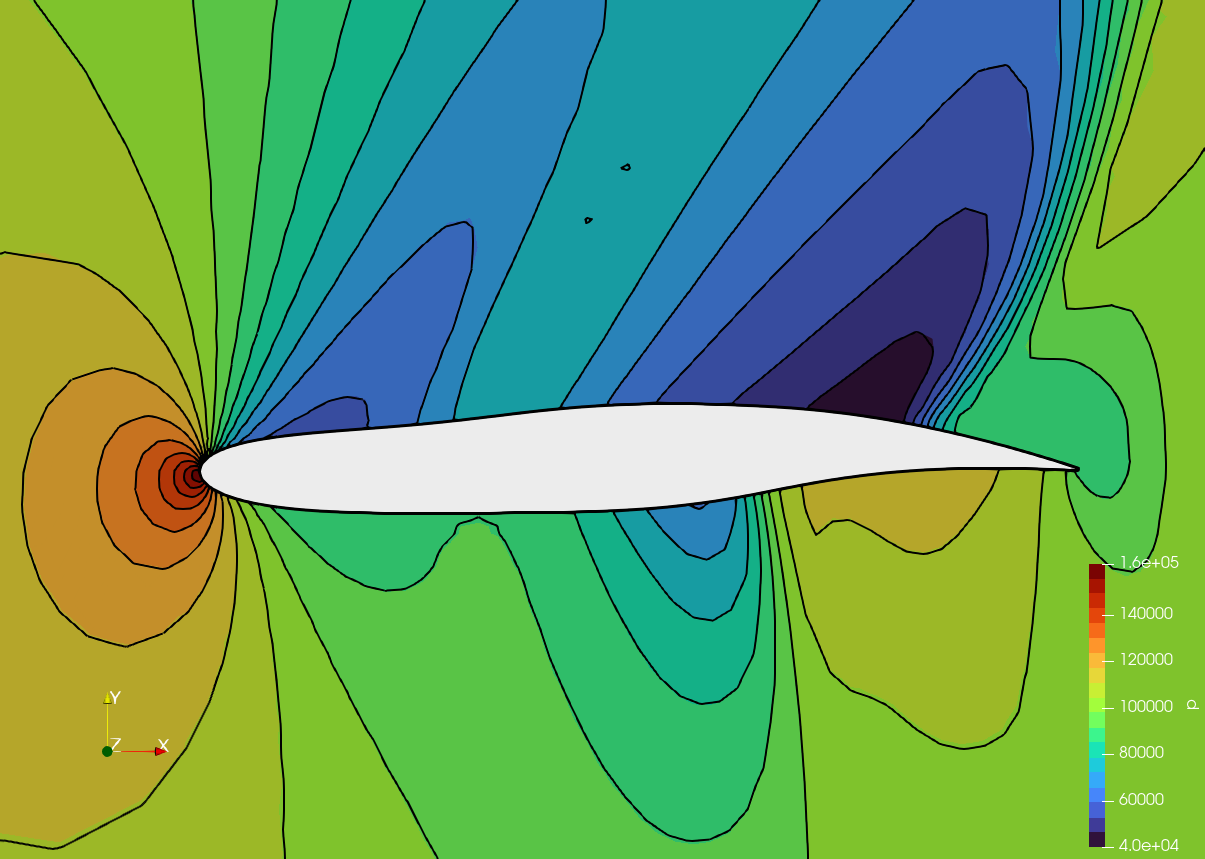}
        \caption{Design 1: Lowest \(C_{D,1}\) and \(C_{D,2}\)}
        \label{fig:pressure-cd1}
    \end{subfigure}\hfill
    \begin{subfigure}[t]{0.32\linewidth}
        \centering
        \includegraphics[width=\linewidth]{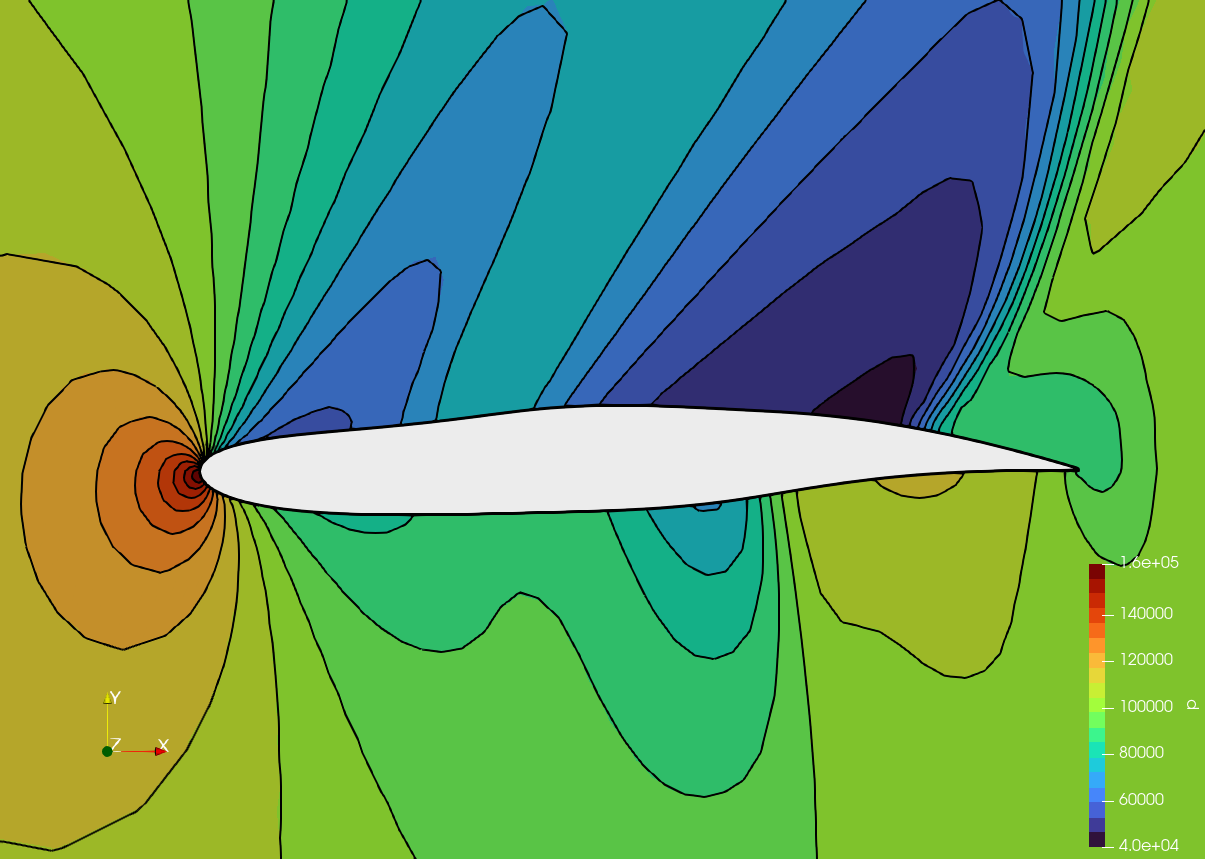}
        \caption{Design 2: Lowest \(C_{D,3}\)}
        \label{fig:pressure-cd3}
    \end{subfigure}\hfill
    \begin{subfigure}[t]{0.32\linewidth}
        \centering
        \includegraphics[width=\linewidth]{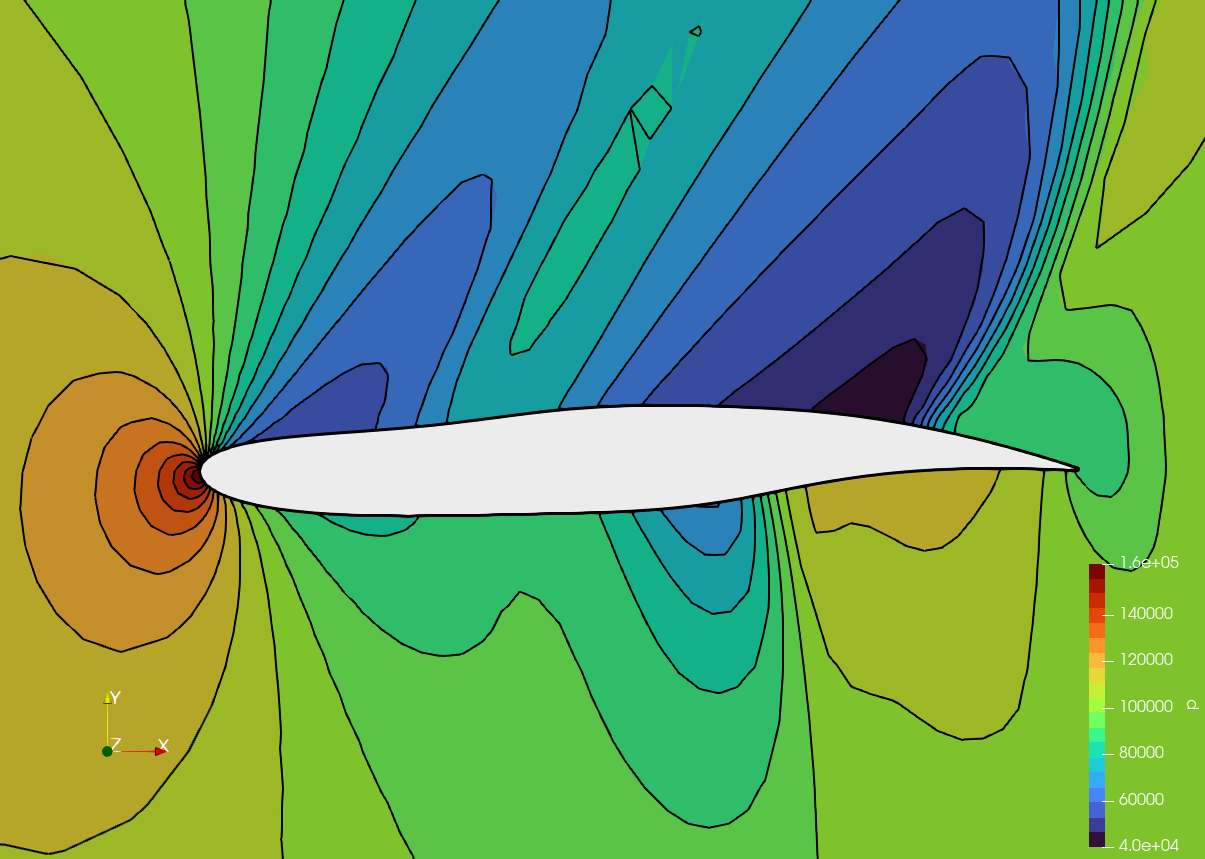}
        \caption{Design 3: Balanced}
        \label{fig:pressure-balanced}
    \end{subfigure}

    \vspace{0.5em}

    \begin{subfigure}[t]{0.65\linewidth}
        \centering
        \includegraphics[width=\linewidth,trim=0 240bp 0 255bp,clip]
            {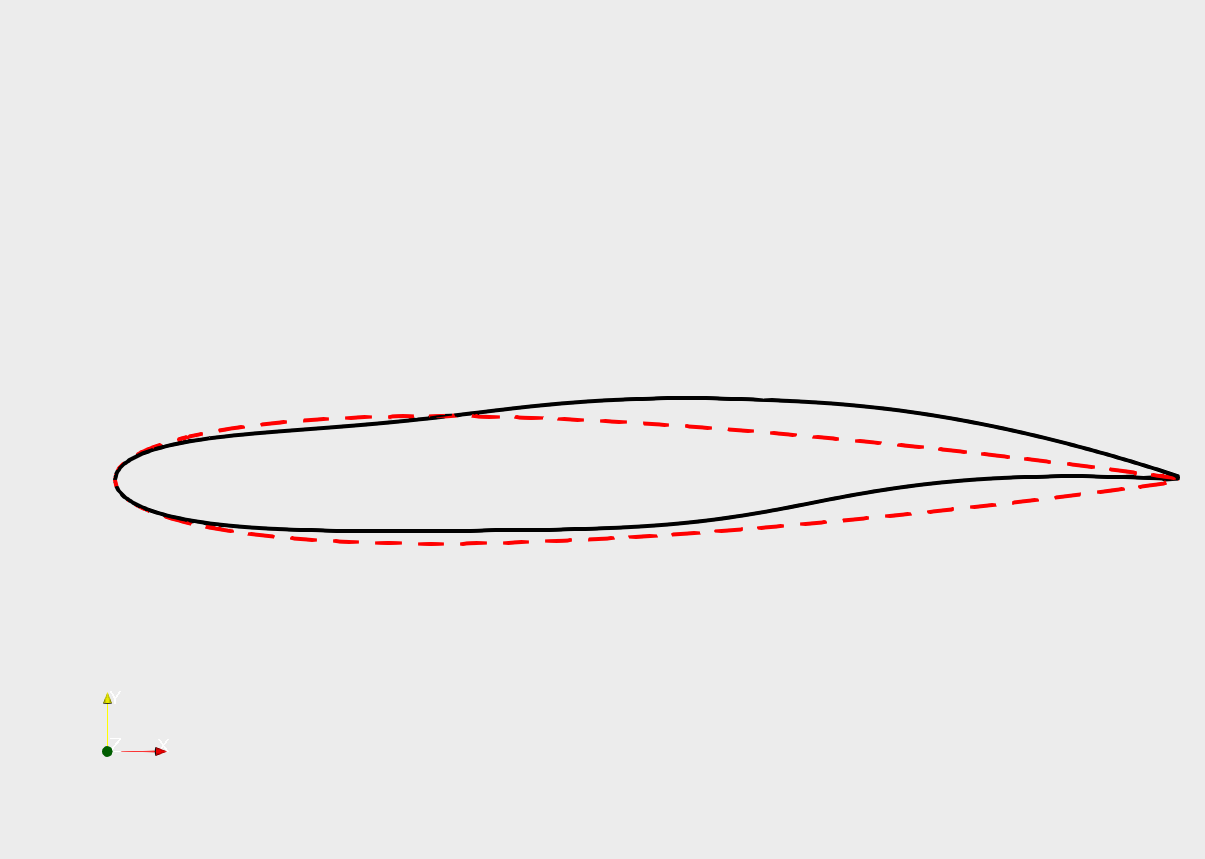}
        \caption{Design 1 profile and NACA~0012 baseline}
        \label{fig:airfoil-comparison}
    \end{subfigure}

    \caption{Optimized NACA~0012 airfoils. Panels (a)--(c) show pressure contours
    at operating condition~2 (\(M_\infty=0.85\), \(Re_c\approx5.0\times10^6\))
    using the same pressure scale in pascals. Panel (d) compares the Design 1
    optimized airfoil profile (solid black) with the baseline NACA~0012 profile
    (dashed red).}
    \label{fig:condition2-pressure-contours}
\end{figure}

Figure \ref{fig:condition2-pressure-contours}(\subref{fig:pressure-cd1}--\subref{fig:pressure-balanced}) demonstrates the pressure contours of the flow around each of the identified designs at operating condition two.
The designs are very similar in shape and in flow interaction, with the subtle differences in geometry and angle of attack accounting for their differing performances.
The asymmetry between both the top and bottom surfaces and the fore and aft sections is quite typical of transonic airfoils, helping to generate lift and reduce wave drag by delaying the formation of the shock wave.
The consideration of multiple conditions simultaneously imposes inherent design tradeoffs, such that the shock cannot be eliminated completely.
Rather, each optimal design relocates the upper surface shock closer to the trailing edge of the airfoil, around $0.85\frac{x}{c}$.
This both reduces drag and allows for a large region of low pressure along the top of the airfoil, which is necessary to meet the lift constraints.
Designs $1$ and $3$ have increased aft camber relative to design $2$, which is relatively flatter.

Figure \ref{fig:condition2-pressure-contours}(\subref{fig:airfoil-comparison}) compares the original NACA~0012 airfoil (in dashed red) against Pareto optimal design $1$ (in black).
Near the leading edge, the optimized airfoil is thinner and relatively flat.
Around mid-chord, we see a larger curve, preventing the formation of the shock too early.
As we approach the trailing edge, the aforementioned aft camber is clear in the optimized airfoil, which helps lift generation.
As noted earlier, the leading and trailing edge control points were fixed, which clearly leaves both intact relative to the NACA~0012 baseline.
This decision likely restricts optimization slightly, but allows the chord line to remain fixed.

\begin{figure}[htbp]
    \centering
    \includegraphics[width=0.8\textwidth]{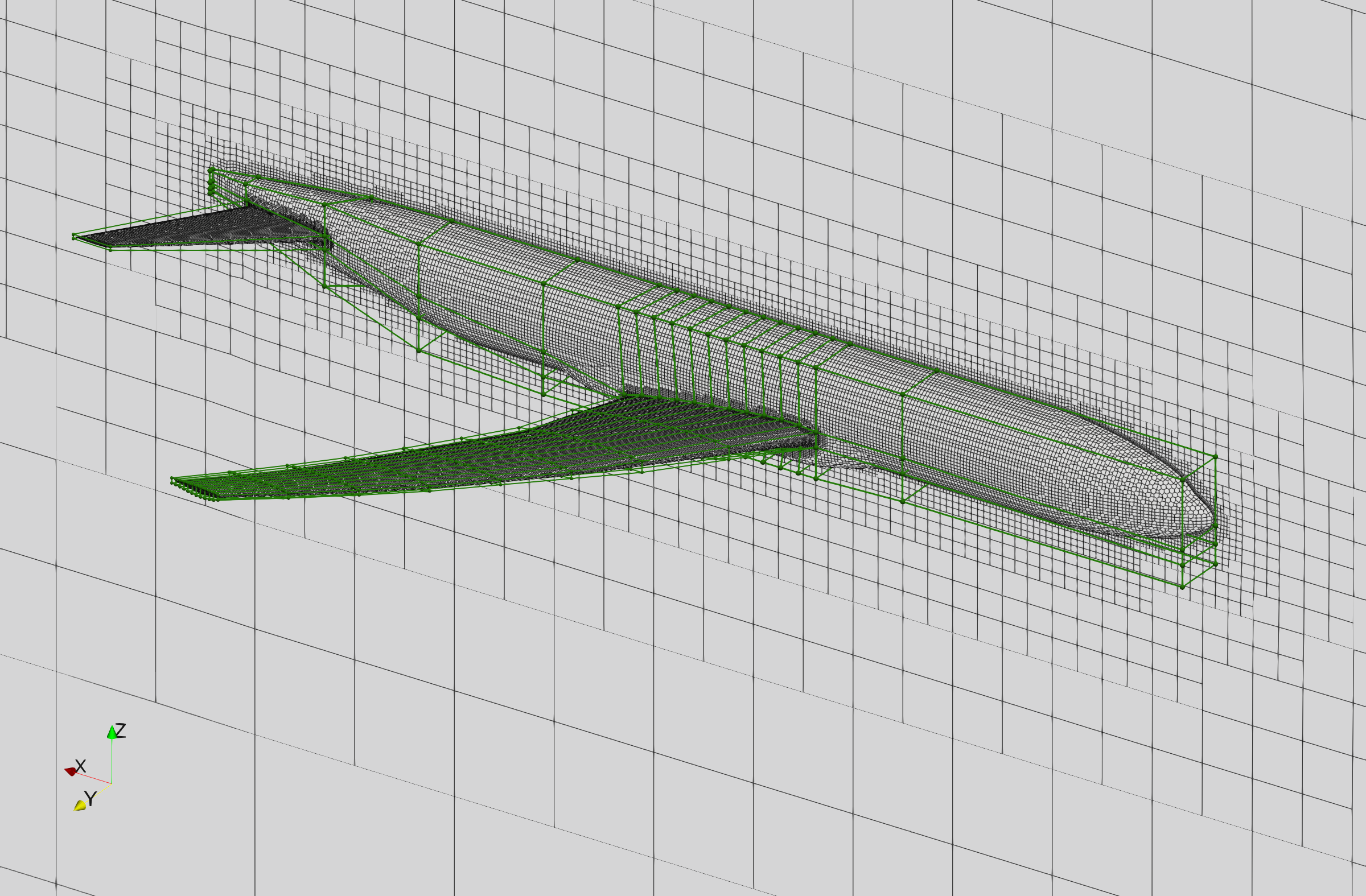}
    \caption{NASA CRM wing--body--tail half-model mesh and FFD control points.}
    \label{fig:CRM_mesh_and_FFD}
\end{figure}

For our final experiment, we conduct aerodynamic shape optimization on the NASA CRM wing--body--tail half-model, with no nacelles or pylons, using a configuration adapted from the DAFoam DPW4 aircraft tutorial \cite{DAFoamDPW4Tutorial}. The mesh contains approximately $860{,}000$ finite-volume cells, with symmetry imposed at $y=0$, as shown in Figure \ref{fig:CRM_mesh_and_FFD}. The baseline mesh is generated using OpenFOAM's \texttt{snappyHexMesh}, and volume-mesh deformations are propagated using IDWarp.

The steady compressible RANS equations are solved using DAFoam's \texttt{DARhoSimpleCFoam} solver with the Spalart--Allmaras fv3 turbulence model and wall functions. The freestream pressure and temperature are fixed at $101{,}325\,\mathrm{Pa}$ and $300\,\mathrm{K}$; velocity and dynamic viscosity are set to realize the Mach and Reynolds numbers in Table \ref{tab:crm-operating-conditions}. The aerodynamic reference chord is $c_{\mathrm{ref}}=7.00532\,\mathrm{m}$, and the half-model reference area is $S_{\mathrm{ref}}=191.845\,\mathrm{m}^2$. Force and moment coefficients use the integrated loads on the wing, body, and tail. The pitching moment is taken about the $y$ axis through $(33.6779,11.9063,4.5199)\,\mathrm{m}$ and normalized using $S_{\mathrm{ref}}$ and $c_{\mathrm{ref}}$. The primal residual target is $10^{-8}$, with a maximum of $3000$ iterations and DAFoam's residual acceptance limit of $10^{-6}$.

\begin{table}[htbp]
    \centering
    \caption{Operating conditions for CRM shape optimization. Reynolds numbers use $c_{\mathrm{ref}}=7.00532\,\mathrm{m}$.}
    \label{tab:crm-operating-conditions}
    \begin{tabular}{ccc}
        \toprule
        Operating point & $M_\infty$ & $Re_{c_{\mathrm{ref}}}$ \\
        \midrule
        1 & 0.82 & $4.82\times10^6$ \\
        2 & 0.85 & $5.00\times10^6$ \\
        3 & 0.88 & $5.18\times10^6$ \\
        \bottomrule
    \end{tabular}
\end{table}

All three CFD conditions for $2000$ designs were precomputed, giving $6000$ design--condition evaluations for offline optimization. Each design uses the same geometry and angle of attack at all three conditions; lift matching and pitching-moment trim are disabled. The dataset-generation jobs on Texas A\&M's ACES supercomputer were configured to use one exclusive CPU node, $96$ MPI ranks, and $480\,\mathrm{GB}$ of requested memory per job, with DAFoam~5.1.1 supplied through a Singularity container.
For the CRM case, we consider an optimization problem that has been adapted from the ADODG, maximizing the lift-to-drag ratio.
We thus define the constrained multi-objective optimization problem:
\begin{equation}
\begin{aligned}
    \max_{(\mathbf{x},\alpha) \in \mathcal{X}} \quad
    & \left\{
    \frac{C_{L1}}{C_{D1}},
    \frac{C_{L2}}{C_{D2}},
    \frac{C_{L3}}{C_{D3}}
    \right\} \\
    \text{s.t.} \quad
    & C_{L2} \geq 0.5 \\
    & C_{M2} \geq -0.17.
\end{aligned}
\label{eq:crm_optimization}
\end{equation}

The problem has $227$ input dimensions: $226$ geometry variables and one angle of attack. The geometry variables comprise $216$ vertical wing FFD displacements on a $12\times9\times2$ lattice (chordwise, spanwise, and lower/upper), nine wing-twist increments about a swept quarter-chord reference axis, and one horizontal-tail incidence increment. Zero geometry increments recover the baseline aircraft. The bounds used to generate the dataset are given in Table \ref{tab:crm-design-variables}.

\begin{table}[htbp]
    \centering
    \caption{CRM design variables and sampling bounds. Geometry variables are increments from the baseline; angle of attack is absolute. Here, $c_j^{\mathrm{FFD}}$ is the reference FFD chord at spanwise station $j$.}
    \label{tab:crm-design-variables}
    \begin{tabular}{lcl}
        \toprule
        Variable & Number & Bounds \\
        \midrule
        Wing FFD $z$ displacement & 216 & $[-0.005c_j^{\mathrm{FFD}},\,0.005c_j^{\mathrm{FFD}}]$ \\
        Wing-twist increment & 9 & $[-1^\circ,\,1^\circ]$ \\
        Tail-incidence increment & 1 & $[-5^\circ,\,5^\circ]$ \\
        Angle of attack & 1 & $[0^\circ,\,6^\circ]$ \\
        \bottomrule
    \end{tabular}
\end{table}

The wing-twist profiles have a root-to-tip increment difference of at most $2^\circ$, with finite-difference slope and curvature limited to $3^\circ$ per unit normalized span and $12^\circ$ per unit normalized span squared, respectively. FFD motions are sampled as smooth common and opposite lower/upper displacements to vary camber and thickness, with $60\%$ and $40\%$ of the displacement budget allocated to these motions. Gaussian smoothing lengths are $0.18$ of normalized chord and $0.16$ of normalized span. Paired leading- and trailing-edge displacements sum to zero, and the lower/upper FFD cage gap remains between $80\%$ and $120\%$ of baseline. These restrictions define the sampling domain; aerodynamic feasibility is determined by Eq.~\ref{eq:crm_optimization}.

The $2000$-point design of experiments uses random seed $20261106$. Smooth wing-twist profiles are selected by a greedy maximin criterion from $8000$ hit-and-run candidates. Tail incidence and angle of attack are stratified, with one sample in each of $2000$ marginal intervals. Smoothed FFD fields are paired with these angle samples using the best of eight randomized pairings, scored by minimum distance with equal weighting of normalized wing-twist, tail, FFD, and angle-of-attack blocks. Thus, the full design matrix retains the correlations imposed by the geometric restrictions.

Before each CFD solve, the deformed volume mesh is checked. For a rejected mesh, the campaign retries common wing-twist and FFD amplitude factors of $0.75$, $0.5$, $0.25$, and $0$, while retaining tail incidence and angle of attack. The accepted scale is shared by all three operating conditions, and the actual scaled inputs are recorded with the results.

The GP model is initialized with $250$ seed points, and each optimizer is run for 200 iterations or until it runs out of memory. For this case, we test against a more limited suite of optimizers, as computational resources were limited.

\begin{figure}[htbp]
    \centering
    \includegraphics[width=0.8\textwidth]{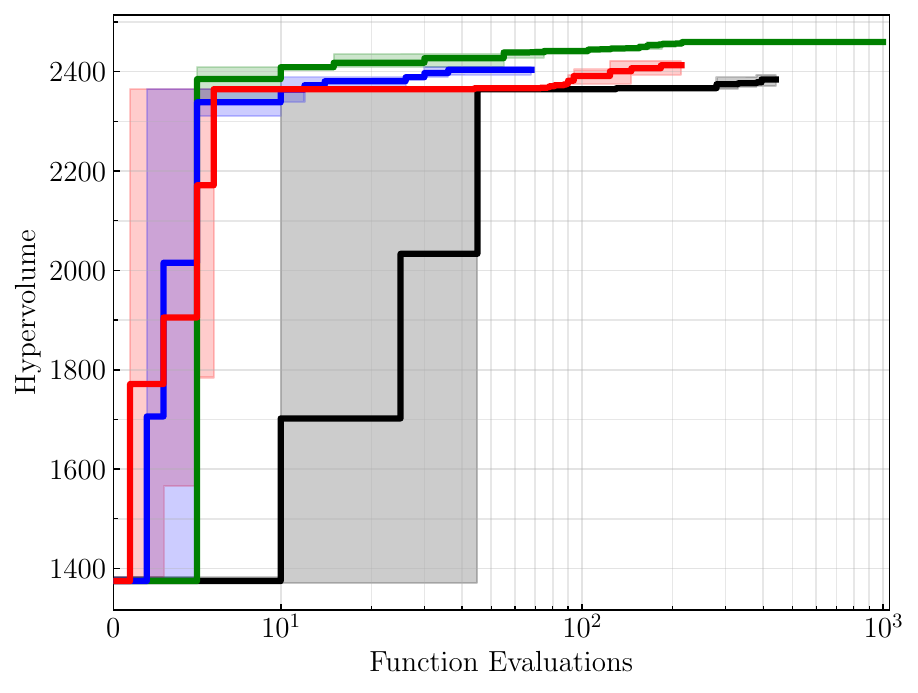}
    \caption{NASA CRM experiment hypervolume comparisons.}
    \label{fig:CRM_HV}
\end{figure}

 Figure \ref{fig:CRM_HV} demonstrates the hypervolume histories for each method.
 First, note that HVKG terminates much earlier than the other methods.
 This is due to memory shortage, which becomes a problem with increasing model complexity for HVKG, based on how the acquisition function decouples.
 Here, we see that qNEHVI has a marginally higher final hypervolume than $q\texttt{POTS-DOE}$, unlike what was found in the previous case.
 We postulate that this is due to both the high dimensionality of the problem and the tabular nature of the data.
 As dimensionality increases, the number of samples drawn from the model posterior must also increase for the inner optimization loop of $q\texttt{POTS-DOE}$, but the ratio of samples to dimensions must decrease to keep the problem tractable.
 This theoretically decreases the quality of the inner optimization, which results in slightly poorer performance than we saw in the lower dimensional cases.
 The tabular data also restrict the ability to acquire new points, which could have a particularly adverse effect on our method.

Comparing $q\texttt{POTS-DOE}$ to its coupled counterpart, however, we see that it finds an equivalent final hypervolume in far fewer function evaluations.
Table \ref{tab:crm-cfd-evaluation-counts} illustrates the theoretical computational savings in terms of a reduction in expensive CFD calls.
For this case, the savings are purely theoretical, given that offline optimization was done.
Notably, decoupling reduces evaluations by a staggering $66\%$, and almost completely reduces the need to evaluate the third operating condition.
Again, note that the nominal operating condition (condition 2) is evaluated the most.
This demonstrates that our method is able to intelligently determine that the nominal condition is the most valuable, and is highly informative to the off-design conditions.

\begin{table}[htbp]
\centering
\caption{Coupled and decoupled CRM CFD evaluation counts over 200 acquisitions, excluding seed evaluations.}
\label{tab:crm-cfd-evaluation-counts}
\begin{tabular}{lrrr}
\toprule
Simulation & Decoupled evaluations & Coupled evaluations & Reduction (\%) \\
\midrule
CFD 1 & 63 & 200 & 68.50 \\
CFD 2 & 137 & 200 & 31.50 \\
CFD 3 & 4 & 200 & 98.00 \\
\midrule
\textbf{Total} & \textbf{204} & \textbf{600} & \textbf{66.00} \\
\bottomrule
\end{tabular}
\end{table}

\begin{figure}[htbp]
    \centering
    \includegraphics[width=0.8\textwidth]{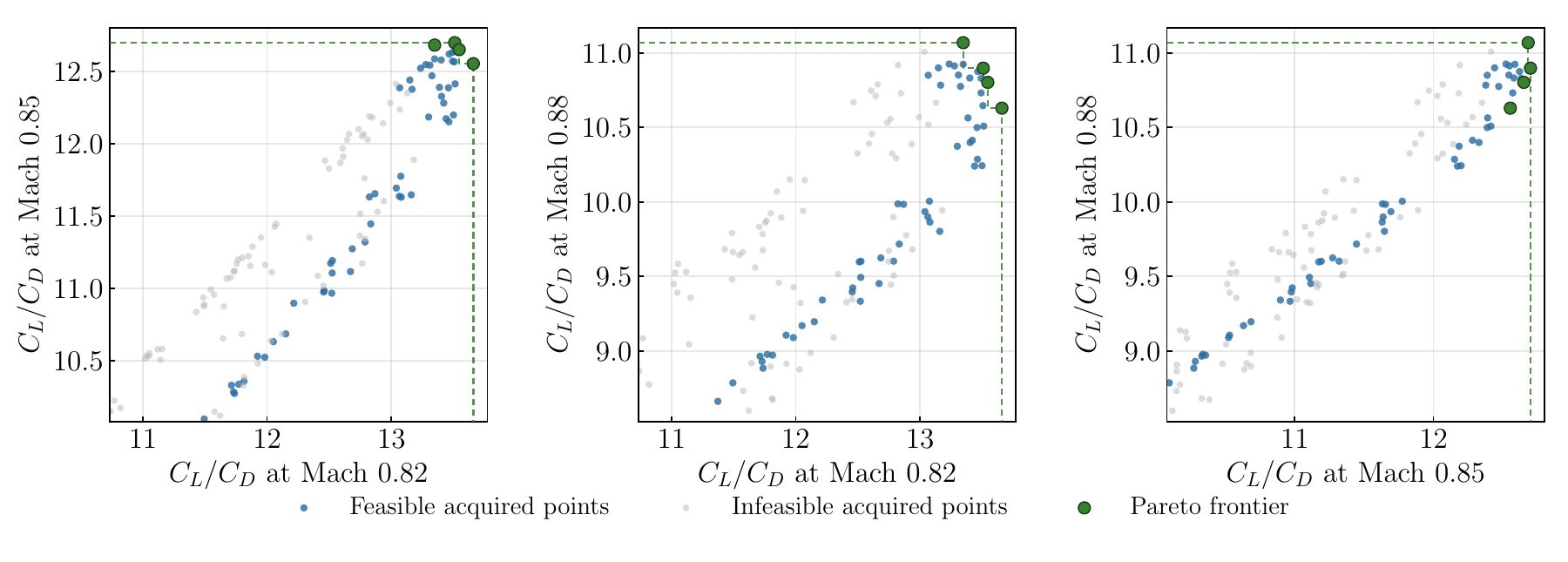}
    \caption{Pareto Frontier and acquisitions for $q\texttt{POTS-DOE}$ on the NASA CRM experiment.}
    \label{fig:CRM_PF}
\end{figure}

In Figure \ref{fig:CRM_PF}, we show the Pareto Frontier for $q\texttt{POTS-DOE}$, as well as the acquisitions made by the optimizer.
We identify several high-quality designs that improve upon the performance of the base CRM at each condition.
Notably, the Pareto Frontier designs are conflicting with one another, such that there is no single design with the best performance at all three conditions.
This illustrates the need for multiobjective optimization for ASO.
At the nominal condition, the highest increase in $\frac{C_L}{C_D}$ relative to the base CRM is $3.91\%$.
For this design, and all those on the Pareto Frontier, we find that $C_L$ drives the performance increase, with drag increasing at each point as well.

\begin{figure}[tbp]
  \centering
  \includegraphics[width=\linewidth,height=.8\textheight,keepaspectratio]{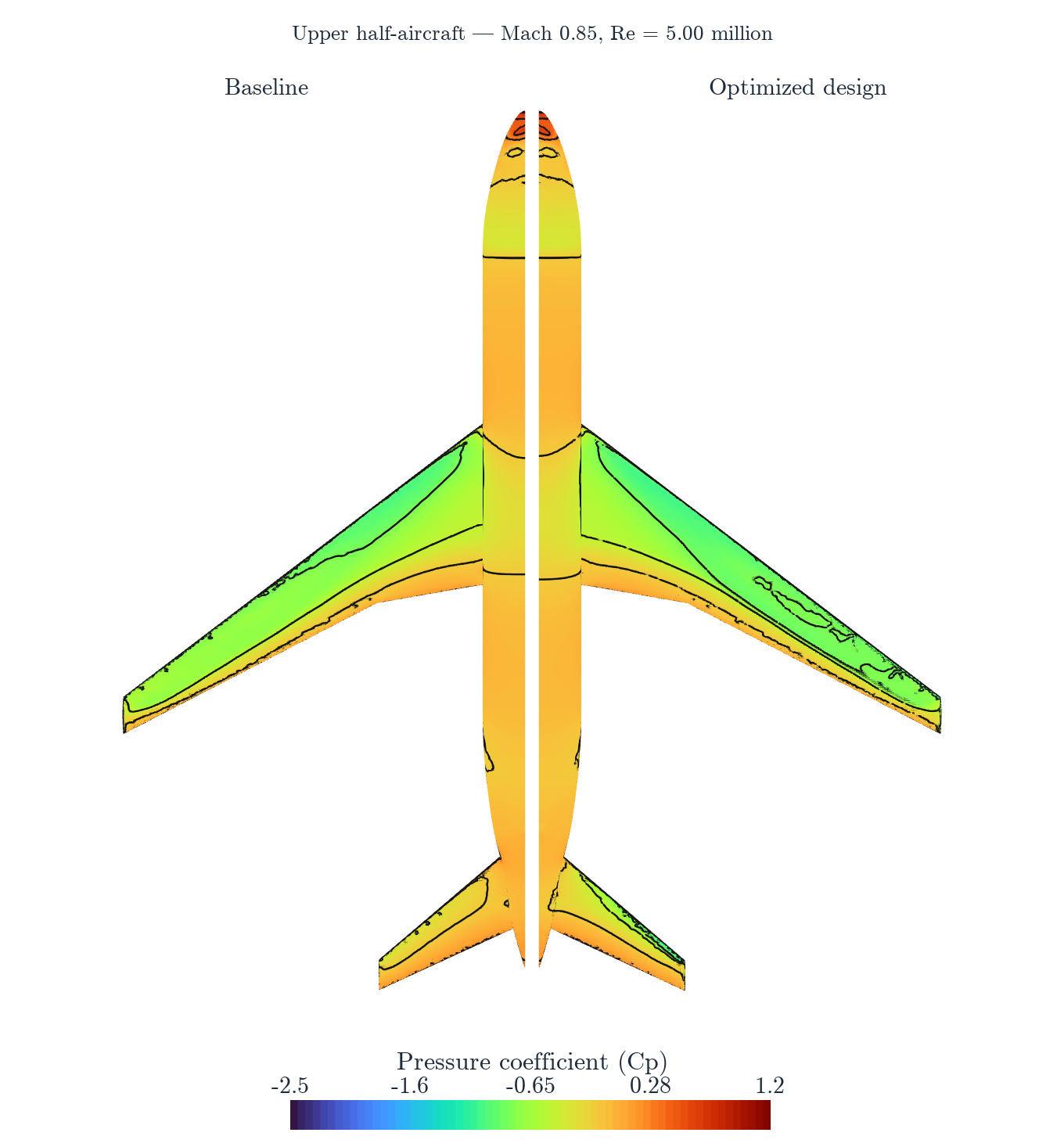}
  \caption{Upper-surface pressure coefficient for the undeformed CRM baseline
  (left) and optimized design (right) at nominal Mach~0.85.
  Both halves use the same coefficient of pressure scale.}
  \label{fig:crm0730-surface-comparison}
\end{figure}

To see how the designs improve upon the base CRM, we now compare the shape and flow around a Pareto optimal design with those of the baseline CRM.
Figure \ref{fig:crm0730-surface-comparison} compares the coefficient of pressure over the top half of the aircraft for the baseline CRM and an optimized design.
On the inner section of the wing, nearer to the root, the flows are markedly similar, with much of the difference in the flow characteristics occurring further down the span, near the tip of the wing.
Moving along the spanwise direction towards the tip, the coefficient of pressure towards the leading edge of the optimized design decreases, resulting in increased suction and lift generated by the wing overall.
This pressure drop also causes the shock at about the $60\%$ chord location to increase in strength, which also increases drag.
Looking at the tail, we again see that the leading edge has a much lower coefficient of pressure, with a shock also forming near the leading edge.
This also causes an increase in the lift and drag generated by the tail.

\begin{figure}[tbp]
  \centering
  \includegraphics[width=\linewidth,height=.8\textheight,keepaspectratio]{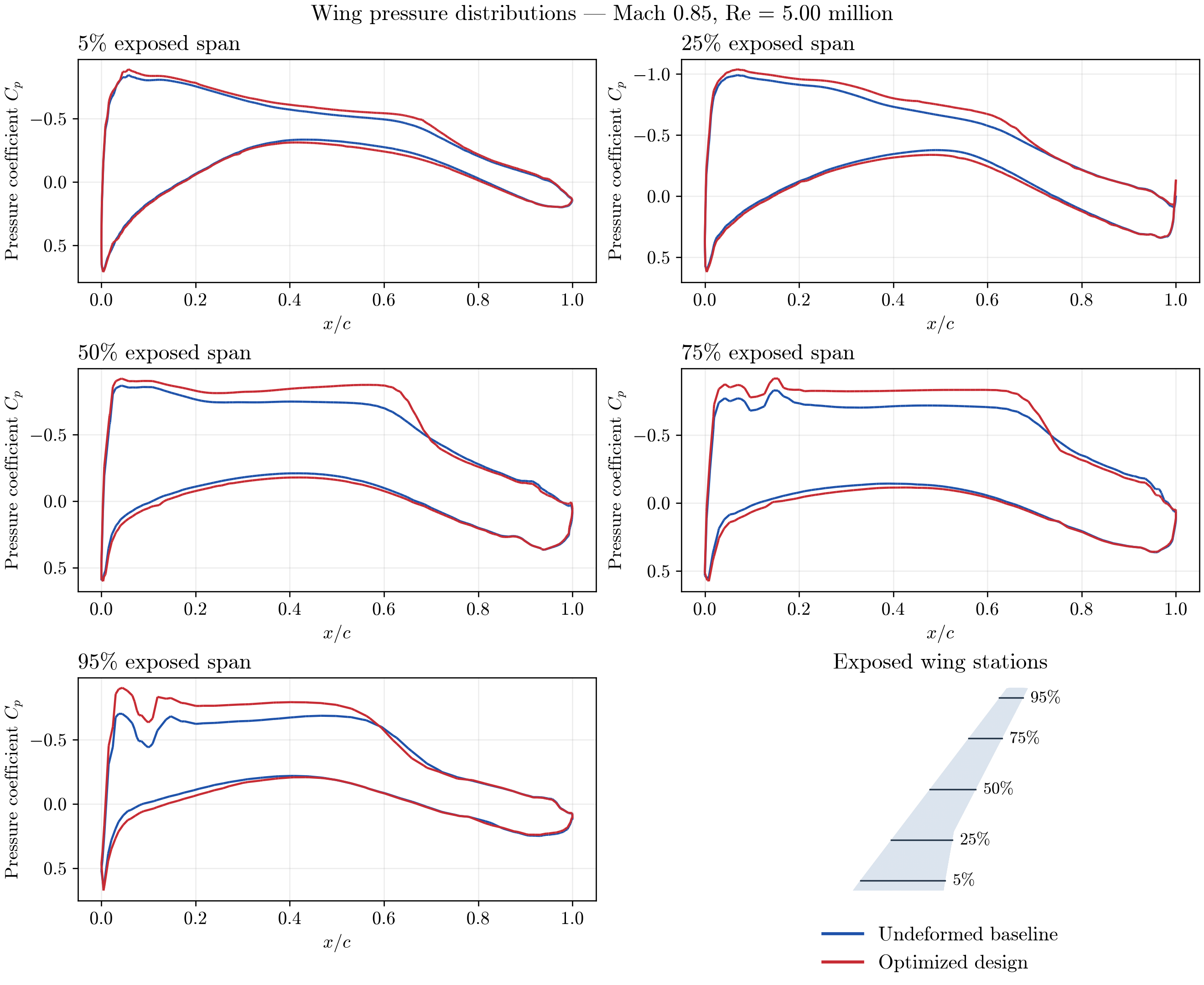}
  \caption{Wing pressure coefficient $C_p$ versus local $x/c$ for the
  undeformed CRM and optimized design at nominal Mach~0.85.
  The vertical axis is inverted to show suction upward.}
  \label{fig:crm0730-wing-cp}
\end{figure}

We can more clearly show the difference in pressure coefficient along the wing by analyzing a set of representative locations, as demonstrated in Figure \ref{fig:crm0730-wing-cp}.
Here, the blue line corresponds to the undeformed baseline, while the red is the optimized design.
At each section, the optimized design contains a larger bounded region, corresponding to an increase in the lift generated by the wing.
The difference in pressure mainly occurs in the first $60\%$ of the chord, and becomes more prominent as we move down the span.
We also see a steepening of the pressure difference at the shock location, which means that the optimized design actually strengthens the shock and increases drag along with its increase in lift.

\begin{figure}[tbp]
  \centering
  \includegraphics[width=\linewidth,height=.8\textheight,keepaspectratio]{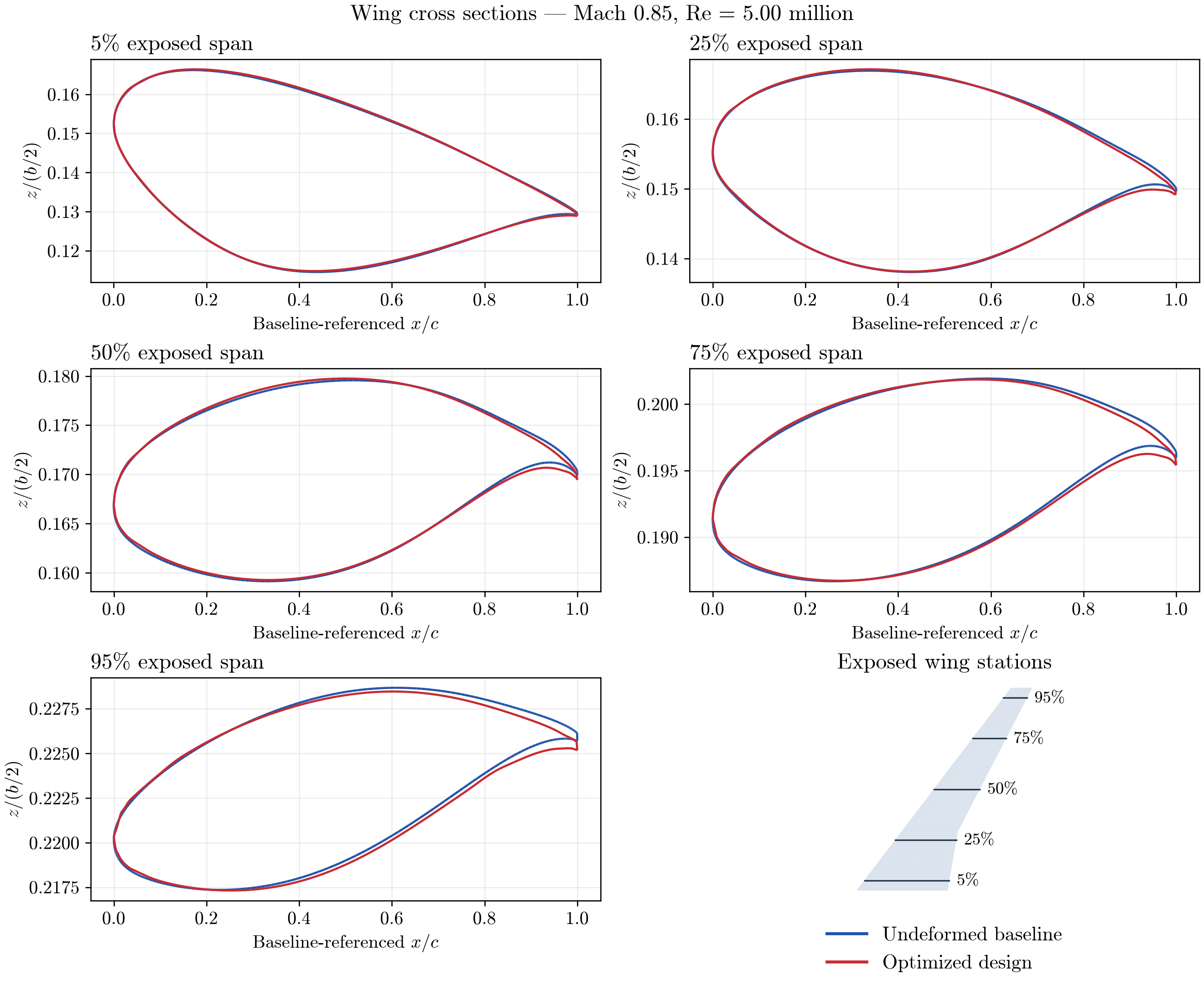}
  \caption{Wing sections for the undeformed CRM and optimized design at
  five stations along the wing span. The chord-wise coordinate uses
  the baseline chord at each location.}
  \label{fig:crm0730-wing-sections}
\end{figure}

Looking at the cross-sectional shapes of the baseline and optimized design, as shown in Figure \ref{fig:crm0730-wing-sections}, we note that the actual change in wing shape is extremely subtle.
As you move down the span, the differences in the cross-sectional shapes of the baseline and optimized designs increase, which corresponds to pressure coefficient differences increasing down the span.
This demonstrates an increasing aerodynamic sensitivity to change in shape as you move down the span.
We also see the largest difference in the optimized design at the trailing edge for each location.

\begin{figure}[tbp]
  \centering
  \includegraphics[width=\linewidth,height=.8\textheight,keepaspectratio]{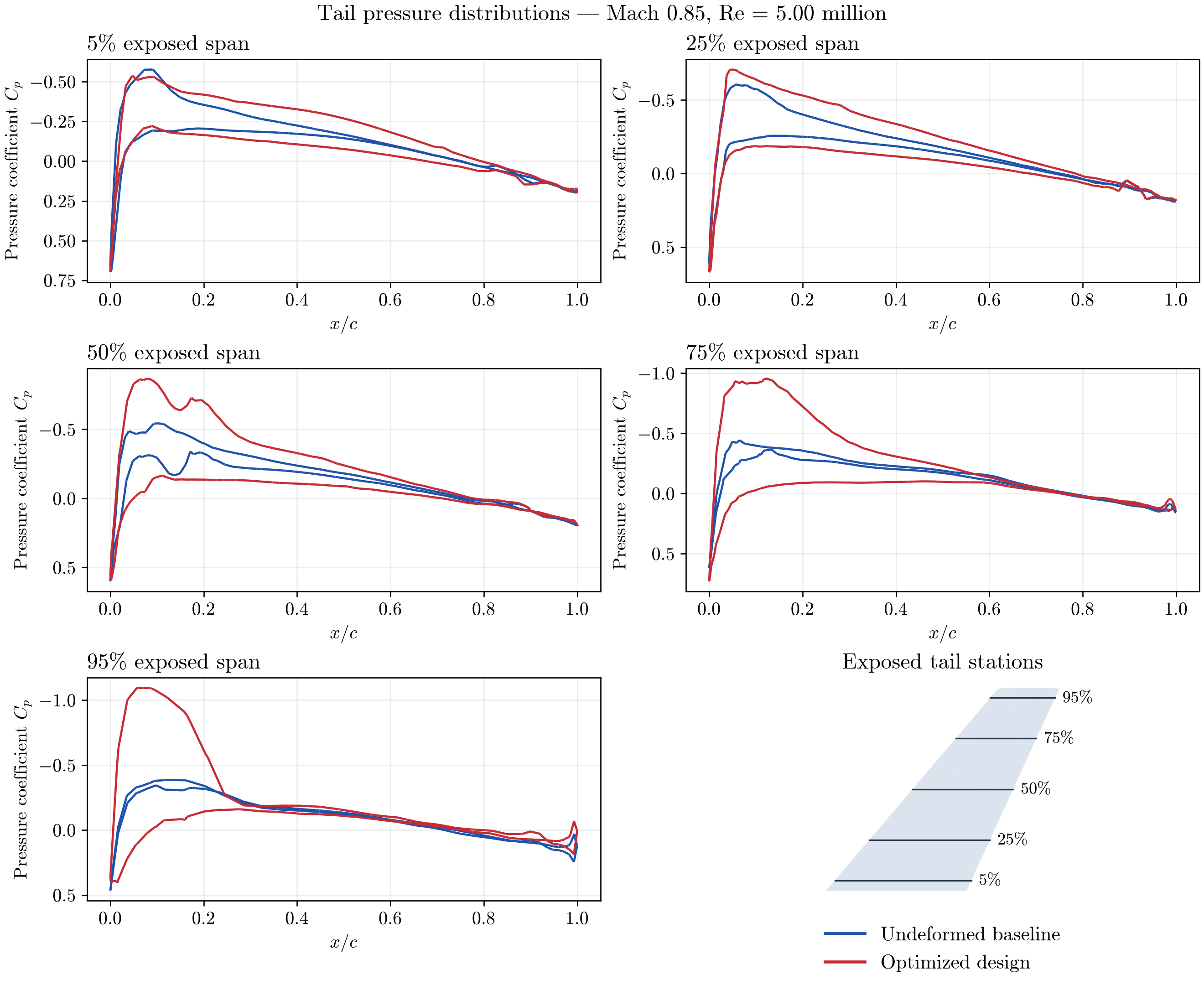}
  \caption{Horizontal-tail pressure coefficient $C_p$ versus local $x/c$
  for the undeformed CRM and optimized design at nominal Mach~0.85.
  The vertical axis is inverted to show suction upward.}
  \label{fig:crm0730-tail-cp}
\end{figure}

\begin{figure}[tbp]
  \centering
  \includegraphics[width=\linewidth,height=.8\textheight,keepaspectratio]{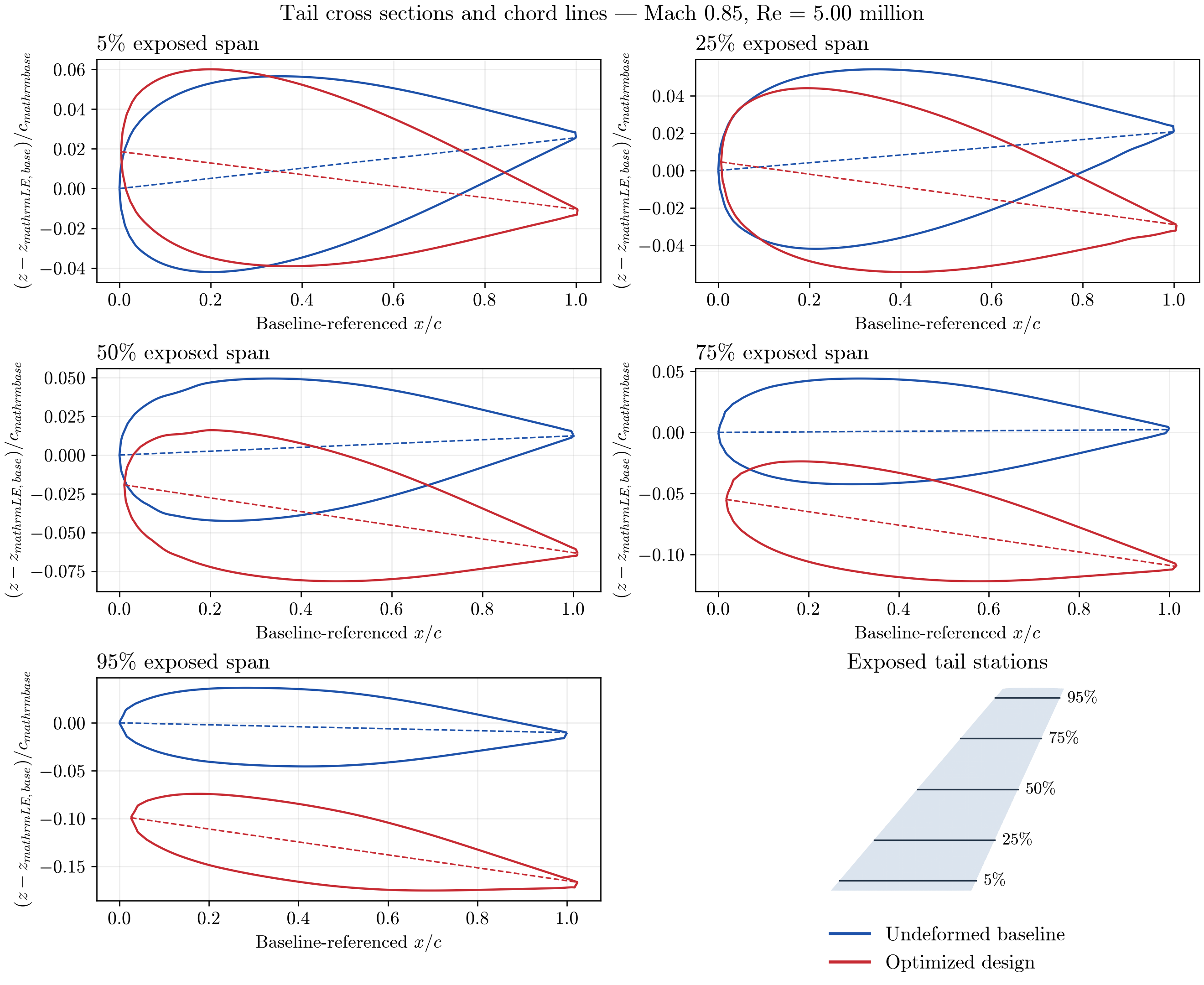}
  \caption{Smoothed horizontal-tail sections for the undeformed CRM and
  optimized design at five stations along the exposed tail span.
  Dashed lines connect the leading and trailing edges.}
  \label{fig:crm0730-tail-sections}
\end{figure}

Interestingly, the tail has a much more drastic difference between the optimized and baseline designs, as shown in Figures \ref{fig:crm0730-tail-cp} and \ref{fig:crm0730-tail-sections}.
Looking at the pressure coefficient along the chord, we again see that the area between the optimized design pressure curves (shown in red) is larger at each location than that for the baseline CRM.
As we move down the span, we see this pressure difference between the top and bottom surfaces increase drastically for the optimized design, with a strong suction at the leading edge.
As such, the optimized design generates substantially more lift than the baseline, with a higher proportion generated near the leading edge, which is to be expected.
Because of this substantial pressure drop, the optimized wing also sees the formation of a moderately weak shock near the tip, as seen at the $95\%$ spanwise location.
Thus the tradeoff for increased lift is also an increase in wave drag.
This more drastic change in pressure distribution for the tail can be explained by the more drastic change in twist angle at each representative spanwise location on the tail, as seen in Figure \ref{fig:crm0730-tail-sections}.
Here, we note that the chord line incidence angle increases across each location.
Logically, this corresponds to the increase in lift that we identified previously.
Working down the span, the optimized tail moves further from the baseline, due to the increased twist.


Thus, the optimized design increases the lift-to-drag ratio substantially by generating more lift from the wing and tail, with the tail seeing a more drastic change.
This corresponds to an increase in drag as well, but the overall ratio still increases.
Although it does not achieve the highest hypervolume, $q\texttt{POTS-DOE}$ identifies a competitive and rich set of Pareto optimal designs, which improve upon the baseline CRM while respecting the tradeoffs between the operating conditions.

\FloatBarrier
\section{Conclusion}
\label{sec:conclusion}
Given that an aircraft's operating conditions are in constant flux throughout the flight envelope, principled aerodynamic shape optimization must consider multiple representative operating conditions at once, rather than using a single operating condition. In this manner, we identify designs that are optimal under a wider range of conditions, while considering the natural trade-offs.
This comes with a great increase in cost that scales with the number of operating conditions used, especially when using expensive CFD simulations.
To combat this problem, we propose utilizing decoupled observations.
Current decoupling methods, however, are prohibitive in that they often rely too heavily on cost, requiring the user to ascribe different arbitrary cost values for each task.
This is impractical in practice, and these methods can be sensitive to the choice of cost, where they may see no benefit under uniform cost (which is our current operational environment).
Further, these methods do not take into account the inherent statistical correlations between tasks, which we argue offer a more principled way to decouple evaluations.
Finally, decoupled evaluations can greatly reduce the cost of the design process, but have not been substantially explored for ASO.
To address these problems, we propose a novel decoupling method for multiobjective Bayesian optimization, $q\texttt{POTS-DOE}$, and apply it to pertinent aerodynamic shape optimization problems.
Rather than blindly decoupling -- which could cause a reduction in performance -- or naively wasting computations on joint evaluations at each iteration, we intelligently choose which outputs to query next in order to maximally increase information gain.
The empirical results demonstrate that decoupling with $q\texttt{POTS-DOE}$ significantly reduces the computational cost of optimization while maintaining designs of superior or competitive quality when compared to existing coupled and decoupled methods.
Thus, the ability to make an informed decision on when and where to decouple is a clear strength of our method.

With the strengths of $q\texttt{POTS-DOE}$, we also acknowledge some current limitations.
First, there is limited application for high-dimensional scaling, which is a known concern and active area of research in the Bayesian optimization community.
This is particularly important for ASO and MDO applications, which often have high-dimensional design spaces.
This is a direction of current and future work.
Second, the exploitation of the modeled correlation can on occasion result in a surrogate that is of lesser quality when the outputs are not correlated in reality, as the model essentially learns "incorrect" or unrealistic output correlations.
Generally, this limits the applicability of our method to problems in which there is a known or likely correlation between outputs.
For ASO and many other engineering design problems, however, this concern does not apply, and we see a great benefit from correlation-aware surrogate modeling.
This is due to the natural correlation between outputs of coupled or related engineering systems.
We also find that constrained optimization problems often benefit greatly from correlation modeling, as the constraints are often heavily correlated to the objectives.

As a preliminary study, we demonstrated that our method of decoupling has strong performance under uniform cost, which is often an appropriate and common environment.
A natural extension of this work then clearly lies in a cost-aware extension of our decoupling method, which has the possibility to further reduce cost when we know that some processes are naturally less expensive to evaluate.
As such, we plan on a cost-aware extension of $q\texttt{POTS-DOE}$ for future work.

\section*{Acknowledgments}
We gratefully acknowledge the support by the Penn State University Graduate Fellowship and the National Science Foundation project CMMI-2552620.  We acknoweldge the Penn State Institute for Computational and Data Sciences (RRID:SCR\_025154)
for providing access to NVIDIA A100 GPUs for running the qPOTS algorithm within the Roar Core Facility (RRID: SCR\_026424). We also acknowledge the Texas A\&M University ACES supercomputer through the NSF-ACCESS program (allocation MCH260151).

\bibliographystyle{unsrtnat}
\bibliography{references}

\end{document}